\documentclass[11pt,oneside]{article}
\usepackage[square, numbers]{natbib}
\usepackage[a4paper, margin=1in]{geometry}
\usepackage[T1]{fontenc}
\usepackage{amsmath, amssymb, amsthm, caption}
\usepackage{xcolor}
\usepackage{mathtools}
\usepackage{amsfonts}
\usepackage{hyperref}
\usepackage{enumerate}
\usepackage{bm, bbm, cancel}
\usepackage{hhline}
\usepackage[french, english]{babel}
\usepackage{float}
\usepackage{enumitem}
\usepackage{algorithm}
\usepackage{algpseudocode}
\usepackage{graphicx}
\usepackage{subcaption}
\usepackage{booktabs}
\usepackage[normalem]{ulem}

\providecommand{\keywords}[1]
{
  \small
  \textbf{\textit{Keywords---}} #1
}
\providecommand{\msccodes}[1]
{
  \small
  \textbf{\textit{MSC codes---}} #1
}

\newcommand{\R}{\mathbb{R}}
\newcommand{\N}{\mathbb{N}}

\newcommand{\xderI}{x^{\prime}}
\newcommand{\xderIj}{x_j^{\prime}}
\newcommand{\xderII}{x^{(2)}}
\newcommand{\xderIII}{x^{(3)}}
\newcommand{\XderI}{X^{\prime}}

\newcommand{\XderIj}{X^{\prime}_{\cdot j}}
\newcommand{\hatXderj}{\widehat{X}_{\cdot j}^{\prime}}
\newcommand{\hatXderI}{\widehat{X}^{\prime}}
\newcommand{\Ej}{E_{\cdot j}}
\newcommand{\Epsilonj}{\varepsilon^{j}_{N,p}}
\newcommand{\Epsiloninfj}{\varepsilon^{j}_{N,\infty}}

\newcommand{\Epsilon}{\varepsilon_{N,p}}

\newcommand{\ddt}{\,\mathrm{d}t}

\newcommand{\inner}[2]{\big\langle #1, #2 \big\rangle}

\newcommand{\Amvegj}{\underset{\E{j}\in\R^k}{\operatorname{argmin}}}

\newcommand{\RN}{R_N}
\newcommand{\RNj}{(R_N)_{\cdot j}}
\newcommand{\RNij}{(R_N)_{ij}}
\newcommand{\E}[1]{\Xi_{\cdot#1}}
\newcommand{\Xistar}{\Xi^*}
\newcommand{\Xistari}[1]{\E{#1}^*}
\newcommand{\Xiij}{\Xi_{ij}}
\newcommand{\Xistarij}{\Xi_{ij}^*}
\newcommand{\hatXiNjlam}{\widehat{\Xi}_{\cdot j,\lambda}^{N}}
\newcommand{\hatXiNijlam}{\widehat{\Xi}_{ij,\lambda}^{N}}
\newcommand{\hatXiNlam}{\widehat{\Xi}_{\lambda}^{N}}
\newcommand{\hatXiN}{\widehat{\Xi}_{0}^{N}}
\newcommand{\hatXiNj}{\widehat{\Xi}_{\cdot j,0}^{N}}

\newcommand{\tildeXiNjlam}{\widetilde{\Xi}_{\cdot j,\lambda}^{N}}

\newcommand{\hatflam}{\hat{f}_{\lambda}^{N}}
\newcommand{\hatfilam}[1]{\hat{f}_{#1,\lambda}^{N}}

\newcommand{\tildeflam}{\tilde{f}_{\lambda}^{N}}

\newcommand\fjstar{f_j}

\numberwithin{equation}{section}

\newtheorem{theorem}{Theorem}[section]
\newtheorem{lemma}[theorem]{Lemma}

\newtheorem{proposition}[theorem]{Proposition}

\theoremstyle{definition}
\newtheorem{definition}[theorem]{Definition}

\newtheoremstyle{assumptionstyle}
  {\topsep}{\topsep}
  {\normalfont}       
  {}                 
  {\bfseries}        
  {}                  
  {.5em}              
  {}                
\theoremstyle{assumptionstyle}
\newtheorem{assumption}{Assumption}

\newtheorem{remark}[theorem]{Remark}

\newtheorem{example}[theorem]{Example}

\title{Convergence of regularized SINDy}

\vspace{2mm}

\author{
	\textsc{Purba Das}\thanks{Department of Mathematics, King's College London, UK (E-mail: \href{mailto:purba.das@kcl.ac.uk}{purba.das@kcl.ac.uk})}
	\and
	\textsc{Martin Dattge}\thanks{Department of Mathematics, King's College London, UK (E-mail: \href{mailto:martin.dattge@kcl.ac.uk}{martin.dattge@kcl.ac.uk})}
    \and
	\textsc{David J. Prömel}\thanks{Mathematical Institute, University of Mannheim, Germany (E-mail: \href{mailto:proemel@uni-mannheim.de}{proemel@uni-mannheim.de})}
}

\begin{document}
\maketitle 
\begin{abstract}
Learning the governing equations of a dynamical system from discrete data yields interpretable models that can be analyzed, simulated, and generalized beyond the observed dataset. The sparse identification of nonlinear dynamics (SINDy) framework achieves this by performing a symbolic regression on appropriate basis functions. While SINDy is widely used, its original thresholding algorithm targets a non-convex problem, and convergence to the underlying vector field remains limited. We address this gap for regularized SINDy, an $\ell^1$-penalized (LASSO-type) convex problem with a unique minimizer, using a single observed trajectory and no probabilistic assumptions.
We show that the estimated vector field converges uniformly along the observed trajectory as the number of observations grows and the regularization vanishes. We also provide explicit rates for first- and second-order finite-difference schemes. Theoretical and numerical examples show that our assumptions cannot be relaxed, and that a fixed regularization parameter, with or without column normalization, can lead to incorrect term selection.
\end{abstract}

\smallskip
\noindent
\keywords{Sparse identification of nonlinear dynamics (SINDy), data-driven discovery of ODEs, regularized regression, convergence rate, finite difference approximation} 

\noindent
\msccodes{
93B30, 62J07, 68W30, 62G08, 65F10
}

\section{Introduction}\label{sec:introduction}
Modelling and learning the governing equations of dynamical systems is a central task for understanding natural phenomena. Ordinary differential equations of the form
\begin{align}\label{eq:dynamics}
    \xderI(t)=f(x(t))
\end{align}
are one of the most commonly used languages for describing time-evolving phenomena in physics \cite{Lorenz1963}, biology and epidemiology \cite{may1975nonlinear}, engineering \cite{maxwell1868governors} and economics \cite{solow1956contribution}. In many applications, the vector field $f$ cannot be directly derived and only high-frequency observations of the system are available. This motivates learning $f$ directly from data \cite{crutchfield1987equations, schotz2026nonparametric}. 

\par Even though the goal is to learn the governing equations of dynamical systems, in practice, one never observes the continuous solution path $t\mapsto x(t)$ itself. Even when the underlying mechanism is a continuous-time dynamical system of the form \eqref{eq:dynamics}, what is available is a finite collection of high-frequency samples $x(t_0),\ldots,x(t_N)$ along a single trajectory, while the time derivative $\xderI(t)$ is usually not observed but needs to be approximated from the available data. The task is therefore to infer, from these samples, a vector field $\hat f$ that accurately approximates the observed dynamics. Many machine learning models like neural networks can approximate $f$ arbitrarily well, but identifying the individual terms governing the dynamics from the learned model parameters is difficult. An explicit expression for $\hat f$, on the other hand, can then be used for prediction and simulation beyond the observed time window as well as for further analysis and control of the system \cite{Brunton2016SINDy}.

\par From a more statistical point of view, a natural approach for an explicit approximation of the vector field is regression. Since we aim to recover a closed-form expression of $f$, and not only its values $f(x(t_m))$ at the observed states, this leads to symbolic regression \cite{kronberger2024symbolic,SchmidtLipson2009}. One way to implement this approach is a regression over a large collection of appropriate (basis) functions. In our setup, the (approximated) derivatives $\xderI$ are regressed on functions of the observed states $x(t_m)$. Mathematically, the selection of such basis functions is justified by the Stone--Weierstrass theorem, as every continuous function on a compact set can be approximated uniformly by polynomials. Hence, truncating a polynomial (or, more generally, a sufficiently rich) basis at a large enough order yields a finite family of candidate functions $\theta_1,\ldots,\theta_k$ whose span approximates $f$ well on the region explored by the data. The downside is that such a library is typically large, while the governing equations of many physical, biological and economic systems only involve a few terms. Hence, one expects $f$ to admit a \emph{sparse} representation in the space of library functions. This motivates replacing an ordinary least squares approach with a sparse or regularized regression approach. Beyond the obvious benefit of recovering an interpretable model, sparsity also reduces the computational cost of further analysis on the identified system, since only a few library functions remain active.

\par This idea was implemented in the \emph{sparse identification of nonlinear dynamics} (SINDy) framework, introduced by Brunton, Proctor and Kutz \cite{Brunton2016SINDy}. In SINDy, the chosen basis functions are evaluated at the observed samples. Then, the approximated derivative matrix $\hatXderI$ is regressed on the resulting data matrix $\Theta(X)$, with sparsity enforced by a sequential thresholded least-squares (STLSQ) algorithm. In contrast to classical linear regression, the regressors are not the data points themselves but a library of nonlinear functions evaluated at them. As a result, the output of the STLSQ algorithm is a sparse coefficient matrix, and $\hat f$ is the linear combination of these coefficients with the library functions, so that only a few of them explain the dynamics. The estimated vector field is thus as regular and interpretable as the (pre-selected) library functions, even if the observed sample path is rough. Since its introduction, SINDy has been extended in several directions. Examples include ODE systems with control \cite{kaiser2018sparse}, partial differential equations \cite{rudy2017PDEs,schaeffer2017PDEs} and integral and weak formulations for noisy data \cite{messenger2021weak,schaeffer2017sparse}. An open-source implementation of SINDy is available in the Python package PySINDy \cite{deSilva2020PySINDy,Kaptanoglu2022PySINDy}.

\par Despite its widespread use and extensions, two fundamental questions about SINDy are largely unexplored: how the estimator is rigorously formulated, and whether it is indeed a consistent estimator. First and foremost, the original SINDy estimator itself has been described only informally. In \cite{Brunton2016SINDy}, the library $\Theta$ is introduced as a map acting on the data matrix $X$, producing the numerical matrix $\Theta(X)$ used in the regression. To write down the identified vector field, the same symbol is then applied to a single state, $\Theta(x^\top)$, which is described as ``a vector of symbolic functions of elements of $x$'', and the model is written as $\xderI=\Xi^\top(\Theta(x^\top))^\top$. This notation merges two different objects, a matrix of numbers built from the data and a vector of functions of the state. Consequently, the transposes not only act on numerical matrices, but on matrices of functions, which makes it, strictly speaking, a mathematically undefined object. Further, this notation leaves open on which domain the estimated vector field is defined. Addressing this question matters for uniqueness of the underlying vector field since a single observed trajectory can only determine the vector field on the states it visits. To the best of our knowledge, no rigorous formulation of the SINDy estimator has been given so far. We provide one, without changing the underlying algorithm: the library is defined as a map on the set $K$ of visited states, and the estimated vector field is obtained by pairing the coefficients with the library functions through the Euclidean inner product, so that transposes only act on numerical matrices and not on a ``matrix of functions''.

Second, if one proposes an estimator of an unknown vector field, a basic requirement is that it is \emph{consistent}, that is, the estimated vector field converges to the true one as more data become available. Classical consistency and convergence results of the LASSO and related estimators do not apply directly, since the chosen library consists of nonlinear library functions $\theta_k$ and the data matrix $ \Theta(X)$ evaluates them along a single deterministic trajectory. The first convergence analysis of the SINDy framework implemented in the STLSQ algorithm is due to Zhang and Schaeffer \cite{ZhangSchaeffer} (see Algorithm \ref{algo:STLSQ}). The algorithm first computes the ordinary least squares solution without enforcing sparsity. Subsequently, each coefficient below a pre-selected threshold is removed, and the remaining ones are refitted in a least-squares regression until the set of non-zero coefficients no longer changes. However, the objective targeted by \cite{ZhangSchaeffer} is non-convex. Hence, its minimizers need not be unique, and a fixed point of the iteration is generally only a local minimizer. Further, their analysis concerns a \emph{fixed} linear system $\Theta(X)\Xi=\hatXderI$. It remains open whether, in the original strong-form setting, the estimated vector field converges to the true underlying vector field as the number of observations $N$ tends to infinity. More recent works analyze this convergence and asymptotic consistency for the weak SINDy algorithm \cite{messenger2025asymptotic,russo2024convergence}. In the context of strong-form PDEs, asymptotic consistency of the $\ell^1$-regularized problem has been explored in \cite{he2022asymptotic}.  

\par The main contribution of this paper is to establish such a convergence result for regularized SINDy in an ODE setup, an $\ell^1$-regularized version of SINDy that enforces sparsity while keeping the optimization problem convex with a unique minimizer (see Theorem \ref{thm:conv_of_reg_sindy}). Further, we provide explicit convergence rates for two of the standard finite-difference schemes implemented in PySINDy~\cite{Kaptanoglu2022PySINDy} (see Proposition \ref{prop:fd_consistency}).\smallskip

\noindent \textit{AI Disclosure.} The authors used Claude (Anthropic) and ChatGPT (OpenAI) to assist with
reviewing proofs, identifying possible gaps in mathematical arguments and coding. The authors evaluated
the suggestions and take full responsibility for the results, proofs, and final text of the paper.\smallskip

\noindent\textit{Acknowledgments.} D. J. Pr\"omel gratefully acknowledges his affiliation with the Department of Mathematics at King’s College London, United Kingdom. \smallskip

\noindent\textit{Outline of the paper.} Section~\ref{sec:main_results} introduces regularized SINDy and states our main results, i.e.~convergence of the estimated vector field, explicit rates for finite-difference schemes, and examples showing why the regularization parameter needs to converge to $0$. Section~\ref{sec:supplementary_remarks} discusses the necessity of each of our assumptions in the main convergence theorem. Section~\ref{sec:proofs} contains the proofs, and Section~\ref{sec:numerics} concludes with numerical examples of the convergence rates for the Lorenz system.

\section{Main results}
\label{sec:main_results}
In this section, we show that, under suitable assumptions, the regularized SINDy solution produces an estimated vector field that converges to the underlying vector field along the observed trajectory. Throughout, let $T>0$ and let an ODE be given by
\begin{equation}\label{eq:ODE}
  \xderI(t)=f(x(t)), \quad t\in[0,T].
\end{equation}
Only the values of a solution $x\colon[0,T]\to\R^d$ of \eqref{eq:ODE} at finitely many time points are observed, whereas the underlying vector field $f\colon\mathbb{R}^d\to\mathbb{R}^d$ is unobserved and should be estimated by regularized SINDy.

\noindent\textit{Notation.} Before introducing regularized SINDy, let us fix some notation. Elements of $\R^n$ are written as tuples $v=(v_1,\ldots,v_n)$ and are identified as column vectors whenever products with matrices are involved. We denote by $\langle v,w \rangle:=\sum_{i=1}^n v_iw_i$ the Euclidean inner product, by $\|v\|_2:=\langle v,w \rangle^{\frac{1}{2}}$ the Euclidean norm and by $\|v\|_1:=\sum_{i=1}^n |v_i|$ the $\ell^1$-norm. For a (finite-dimensional) matrix $A\in\R^{n\times d}$, we denote its $j$-th column by $A_{\cdot j}\in\R^n$, its $i$-th row by $A_{i \cdot}$, and its transpose by $A^\top$. We write $\|A\|_2$ for the spectral norm of $A$. If $A$ is symmetric, we write $\lambda_{\min}(A)$ and $\lambda_{\max}(A)$ for its smallest and largest eigenvalue, respectively.

For a function $g$ with values in $\R^n$, we write $g=(g_1,\ldots,g_n)$ with component functions $g_1,\ldots,g_n$, i.e.~$g(z)=(g_1(z),\ldots,g_n(z))$ for every $z$ in the domain of $g$. 
For $r\in\N\cup\{\infty\}$ and $D$ either a compact interval $[a,b]\subseteq\R$ or $D=\R^d$, $C^r(D,\R^n)$ denotes the set of $r$ times continuously differentiable functions $g\colon D\to\R^n$.
We denote the set of states visited by the trajectory of ODE \eqref{eq:ODE} by
\begin{equation}
\label{eq:K}
     K:=\{x(t):t\in[0,T]\}\subseteq \R^d.
\end{equation}
If $K$ is contained in the domain of $g$, we write $g(x(\cdot))\colon[0,T]\to\R^n$, $t\mapsto g(x(t))$ for its evaluation along the trajectory. For a continuous function $g\colon[0,T]\to\R^n$, we define the norm in which we measure the error of the estimated vector field along the trajectory as
\[
  \|g\|_{\infty}:=\sup_{t\in [0,T]} \max_{1\leq i\leq n}|g_i(t)|.
\]

\subsection{Regularized SINDy}
\label{subsec:regularized_SINDy}
We will now introduce regularized SINDy, its solution and the corresponding estimated vector field. First, we define the data matrices coming from the observed trajectory, as well as the library of pre-selected candidate functions. For $N\in\N$, we assume to observe the trajectory at times $t_m:=mh$, $m=0,\ldots,N$, where $h:=\tfrac{T}{N}$ (see Section~\ref{subsubsec:non_equidistant} for the generalization to non-equidistant samples). The observations of $x(t)$ are collected in a respective data matrix $X\in\mathbb{R}^{(N+1)\times d}$ with entries $X_{mj}=x_j(t_m)$ for $m=0,\ldots,N, \ j=1,\ldots,d$. We denote the library of $k$ pre-selected library functions by
\begin{align*}
  \Theta\colon K &\to \R^k,\\
  z&\mapsto \Theta(z):=(\theta_1(z),\ldots,\theta_k(z)).
\end{align*}
Accordingly, the library data matrix $\Theta(X)\in\R^{(N+1)\times k}$ evaluated at the observed points is given entrywise by
\[
  \big(\Theta(X)\big)_{mi}:=\theta_i(x(t_m)) \quad \text{for} \  m=0,\ldots,N, \ i=1,\ldots,k.
\]
The empirical Gram matrix is denoted by
\begin{equation}\label{eq:empirical_Gram}
  G_N:=h\big(\Theta(X)^\top\Theta(X)\big)\in \mathbb{R}^{k\times k}.
\end{equation}

Since we do not observe exact derivative data, let $\hatXderI\in\R^{(N+1)\times d}$ be an approximated derivative matrix, i.e.~an approximation of the exact derivative matrix $\XderI\in\R^{(N+1)\times d}$, which is defined entrywise as $\XderI_{mj}:=\xderIj(t_m)$ and is well defined by Assumption~\ref{assump:cont}. We write
\begin{equation}\label{eq:approx_der_matrix}
  \hatXderI=\XderI+E,
\end{equation}
where $E:=\hatXderI-\XderI\in\R^{(N+1)\times d}$ is deterministic, and called the derivative error matrix. Observing exact derivative data would thus correspond to $E=\mathbf{0}$. In general, $E\neq \mathbf{0}$ as we have to approximate the derivatives from the observed states $x(t_m)$ using, for example, finite-difference schemes. 

Let $p\in[1,\infty]$ and $j\in\{1,\ldots,d\}$. Then, we define the derivative approximation error of the $j$-th column as
\begin{equation}
\label{eq:der_approx_error}
  \Epsilonj:=
  \begin{cases}
  \big(\frac{1}{N+1}\sum_{m=0}^N |E_{mj}|^p\big)^{1/p},
  &\text{if } 1\leq p<\infty,\\
  \max_{0\leq m\leq N}
  \big|E_{mj}\big|,
  &\text{if } p=\infty,
  \end{cases}
\end{equation}
and the derivative approximation error as $\Epsilon:=\max_{1\leq j\leq d}\Epsilonj$.
Note that $X$, $\hatXderI$, $E$ and $\Theta(X)$ depend on $N$ through the observation times. Where this dependence matters, we write $\Theta^N(X)$ for the library data matrix, otherwise we drop $N$.

The general idea of SINDy~\cite{Brunton2016SINDy} is to regress the approximated derivatives $\hatXderI$ on the library data matrix $\Theta(X)$. Then, the underlying vector field is approximated by a linear combination of the estimated coefficients with the respective library functions. Since the library is typically large while $f$ is expected to involve only a few library functions, sparsity is imposed on the coefficients. In~\cite{Brunton2016SINDy}, this is done by the sequential thresholded least-squares (STLSQ) algorithm, see Algorithm~\ref{algo:STLSQ}. Starting with the least squares solution $\hatXiNj:=(\Theta(X)^\top \Theta(X))^{-1} \Theta(X)^\top \hatXderj$, coefficients below a pre-selected threshold $\alpha>0$ are removed and the remaining ones are refitted until the active set no longer changes. 

\begin{algorithm}[ht!]
  \caption{Sequential thresholded least squares (STLSQ) for the $j$-th column, cf.~\cite[Algorithm 2.1]{ZhangSchaeffer} and \cite[SI Appendix, Code~1]{Brunton2016SINDy}}
  \label{algo:STLSQ}
  \begin{algorithmic}[1]
  \Require $\Theta(X)\in\R^{(N+1)\times k}$ with full column rank, $\hatXderj\in\R^{N+1}$
  \State Set $r=0$; Initialize $\xi_{\cdot j}^{0}= \hatXiNj$ and $S^{-1}=\emptyset$;
  \State Set $S^r=\{i\in\{1,\ldots,k\}:\big|\xi_{ij}^{r}\big| \geq \alpha\}$. Choose $\alpha>0$ such that $S^0\neq\emptyset$;
  \While{$S^r \neq S^{r-1}$}
  \State $\xi^{r+1}_{\cdot j}
  = \underset{\E{j}\in\R^k}{\operatorname{argmin}}\|\hatXderj - \Theta(X)\E{j}\|_2^2$
  such that $\operatorname{supp}(\E{j})\subseteq S^{r}$;
  \State $S^{r+1}=\{i\in\{1,\ldots,k\}:\big|\xi_{ij}^{r+1}\big| \geq \alpha\}$;
  \State $r=r+1$;
  \EndWhile
  \State \Return $\xi^{r}_{\cdot j}$
  \end{algorithmic}
\end{algorithm}

Zhang and Schaeffer~\cite{ZhangSchaeffer} analyzed convergence of Algorithm~\ref{algo:STLSQ} and showed that it terminates after at most $k$ iterations\footnote{In \cite[SI Appendix, Code~1]{Brunton2016SINDy}, a fixed number of ten iterations is performed instead. Since the iterates no longer change once the active set is stationary, cf.~\cite[Eq.~(2.3)]{ZhangSchaeffer}, both versions return the same coefficients whenever the active set stabilizes within ten steps.}, cf.~\cite[Theorem~2.1 and Remark~2.2]{ZhangSchaeffer}, and that every fixed point is a local minimizer of the $\ell^0$-penalized problem
\begin{align}\label{eq:0-normoptim}
  \min_{\E{j}\in\R^k}\big\{h\big\|\hatXderj - \Theta(X)\E{j}\big\|_2^2+\lambda\|\E{j}\|_0\big\},
\end{align}
where $\lambda>0$ and $\|\E{j}\|_0:=\operatorname{card}\{i\in\{1,\ldots,k\}: \Xiij\neq 0\}$ counts the number of non-zero coefficients, cf.~\cite[Eq.~(2.4) and Theorem~2.5]{ZhangSchaeffer}. 
However, problem \eqref{eq:0-normoptim} is non-convex and combinatorial, since in principle all $2^k$ possible active sets have to be compared. Thus, Algorithm~\ref{algo:STLSQ} in general only finds a local minimizer. In order to ensure convexity and a unique global minimizer (if $\Theta(X)$ has full column rank), we replace the $\ell^0$-penalty in \eqref{eq:0-normoptim} by the $\ell^1$-penalty $\lambda\|\E{j}\|_1$. This convex relaxation still promotes sparsity, since it penalizes the absolute size of the coefficients, and its solution can be determined through standard convex optimization methods. The resulting problem is regularized SINDy, which we define formally in Definition~\ref{deff:SINDy_setup} together with the estimated vector field.

\begin{definition}[Regularized SINDy, solution, estimated vector field]
\label{deff:SINDy_setup}
  Let $\lambda\geq 0$, and let $N\geq 1$ be such that $\Theta(X)$ has full column rank. For $j\in\{1,\ldots,d\}$, we call the optimization problem
  \begin{equation}\label{eq:regsindy_problem}
    \min_{\E{j}\in\R^k}\Big\{h\big\|\hatXderj - \Theta(X)\E{j}\big\|_2^2 + \lambda\|\E{j}\|_{1}\Big\}
  \end{equation}
  \emph{regularized SINDy} for the $j$-th component. Its unique minimizer
  \[
    \hatXiNjlam:=\Amvegj\Big\{h\big\|\hatXderj - \Theta(X)\E{j}\big\|_2^2 + \lambda\|\E{j}\|_{1}\Big\}
  \]
  is called the \emph{regularized SINDy solution} for the $j$-th component. We write $\hatXiNlam\in\R^{k\times d}$ for the matrix with these columns. The \emph{estimated vector field} $\hatflam\colon K\to\R^d$ is defined componentwise by
  \begin{align*}
    \hatfilam{j}\colon K &\to \R,\\
    z&\mapsto \hatfilam{j}(z):=\inner{\hatXiNjlam}{\Theta(z)} \quad \text{for} \ j\in\{1,\ldots,d\}.
  \end{align*}
\end{definition}

\begin{remark}
\label{rem:functional_form_comparison} 
  The estimated vector field in \cite{Brunton2016SINDy} is introduced componentwise as $\xderIj=\fjstar(x)=\Theta(x^\top)\Xi_{\cdot j}$ in \cite[Eq.~(4)]{Brunton2016SINDy}, and as $\xderI=f(x)=\Xi^\top(\Theta(x^\top))^\top$ in \cite[Eq.~(5)]{Brunton2016SINDy}. While $\Theta$ has been introduced for data matrices, it is applied to a single state, and $\Theta(x^\top)$ is described as ``a vector of symbolic functions of elements of $x$''. Definition~\ref{deff:SINDy_setup} separates these two roles of $\Theta$ and provides a clean definition of the estimated vector field. First, as Lemma~\ref{lem:vector_field_uniqueness} verifies, the observed data can only identify the underlying vector field along the states visited by the trajectory. Hence, the library $\Theta$ and the estimated vector field $\hatflam$ are defined as functions on the domain $K$. Second, $\hatflam$ is obtained by multiplying the regularized SINDy solution onto the library functions themselves via the Euclidean inner product, whereas the data matrix $\Theta(X)$ only enters the regression problem $\hatXderI=\Theta(X)\Xi$, which we introduced as in \cite[Eqs.~(2)--(3)]{Brunton2016SINDy}. In particular, transposes only act on numeric matrices such as $\Theta(X)$.
\end{remark}

\subsection{Convergence of regularized SINDy}
\label{subsec:convergence_of_sindy}
In order to obtain convergence of the estimated vector field to the ODE vector field, we use the following assumptions throughout. In Section~\ref{sec:supplementary_remarks} we discuss the necessity of these assumptions.

\begin{assumption}\emph{Existence of ODE solution.}\label{assump:cont}
  The observed trajectory $x$ solves ODE \eqref{eq:ODE} for all $t\in[0,T]$ and $x\in C^1([0,T],\mathbb{R}^d)$. The derivatives at the endpoints are understood as the one-sided limits
  \[
    \xderI(0) := \lim_{\delta\downarrow 0}
    \frac{x(\delta)-x(0)}{\delta},
    \qquad
    \xderI(T)
    := \lim_{\delta\downarrow 0} \frac{x(T)-x(T-\delta)}{\delta}.
  \]
  In particular, $\xderI$ exists everywhere on $[0,T]$, is continuous and therefore bounded. Further, $K$ as defined in \eqref{eq:K} is compact as the continuous image of the compact interval $[0,T]$.
\end{assumption}

\begin{assumption}\emph{Continuity of library functions.}\label{assump:lib fn}
  The library functions
  \begin{align*}
    \theta_i\colon K&\to\R,\\
    z&\mapsto\theta_i(z),
  \end{align*}
  are continuous for any $i\in\{1,\ldots,k\}$. Since $K$ is compact by Assumption~\ref{assump:cont}, each library function is bounded and we define $C_\theta := \underset{1\leq i\leq k}{\max}\hspace{0.1cm}\underset{z\in K}{\max} |\theta_i(z)| < \infty.$
\end{assumption}

\begin{assumption}\emph{Positive definite Gram matrix.}\label{assump:gram}
  The continuous Gram matrix $G:=(G_{i,l})_{i,l=1}^k$, defined entrywise as the Riemann integral
  \[
    G_{i,l} := \int_0^T \theta_i(x(t)) \theta_l(x(t))\ddt ,
  \]
  is positive definite.
\end{assumption}

\begin{assumption}\emph{Exact representation.}\label{assump:exactrep}
  The restriction of the true vector field to the observed trajectory lies in the span of the library, i.e.~there exists a coefficient matrix $\Xistar\in\mathbb{R}^{k\times d}$ such that, for all $z\in K$ and $j\in\{1,\ldots,d\}$,
  \[
    \fjstar(z)=\inner{\Xistari{j}}{\Theta(z)}\in\mathbb{R}.
  \]
  Consequently, $\xderIj(t)=\inner{\Xistari{j}}{\Theta(x(t))}$ for all $t\in[0,T].$
\end{assumption}

Under Assumptions~\ref{assump:cont}--\ref{assump:exactrep}, we establish a bound on the coefficient error of the regularized SINDy solution in terms of the regularization parameter and the derivative approximation error, uniformly for all sufficiently large observations. Moreover, as the number of observations tends to infinity and both the regularization parameter and derivative approximation error tend to zero, the estimated coefficients converge to the true coefficients, resulting in uniform convergence of the estimated vector field along the observed trajectory.

\begin{theorem}[Convergence of regularized SINDy]\label{thm:conv_of_reg_sindy}
Let $p\in[1,\infty]$ and let Assumptions~\ref{assump:cont}--\ref{assump:exactrep} hold. Then, there exists $N_0\in\N$ such that $\Theta^N(X)$ has full column rank for all $N\geq N_0$. In particular, the regularized SINDy solution and the estimated vector field from Definition~\ref{deff:SINDy_setup} are well defined for all $N \geq N_0$ and $\lambda \geq 0$, and for every $j\in\{1,\ldots,d\},$
\begin{equation} \label{eq:lasso_fd_bound}
\big\|\hatXiNjlam - \Xistari{j}\big\|_2
\ \leq \ \frac{\sqrt{k}}{\lambda_{\min}(G)}\big(4\,T\,C_\theta\,\Epsilonj + \lambda\big)
    \quad \text{for}\ N \geq N_0,\ \lambda \geq 0 .
  \end{equation} 
  Consequently, if $\lambda=\lambda(N)\to 0$ as $N\to\infty$, then
  \[
    \big\|\hatXiNjlam - \Xistari{j}\big\|_2 \xrightarrow{N\to\infty} 0, \quad \text{when}\quad \Epsilonj\xrightarrow{N\to\infty} 0,
  \]
  and
  \[
    \big\|
    \hatflam(x(\cdot))-f(x(\cdot))
    \big\|_{\infty}
    \xrightarrow{N\to\infty} 0, \quad \text{when} \quad \Epsilon\xrightarrow{N\to\infty} 0.
  \]
\end{theorem}
\noindent For a proof, we refer to Section~\ref{subsec:proof_of_sindy_convergence}. The proof can be generalized to non-equidistant partitions $0=t_0<t_1<\cdots<t_N=T$ with vanishing mesh.
The details of this generalization and others are discussed in Subsection~\ref{subsec:proof_generalizations}.  

Estimate \eqref{eq:lasso_fd_bound} bounds the coefficient error in terms of the derivative approximation error and the regularization parameter. We first deal with the derivative approximation error $4TC_\theta\Epsilonj$, which cannot be influenced by the regularization. In order to obtain explicit convergence rate bounds in $N$, we consider two choices of the approximated derivative matrix.

\begin{definition}[First- and second-order finite differences]\label{def:FD_approximation_schemes}
  Let $\hatXderI\in\R^{(N+1)\times d}$ be the approximated derivative matrix in \eqref{eq:approx_der_matrix} and let $j\in\{1,\ldots,d\}$. The first-order finite difference is defined entrywise by taking forward differences in the interior and a backward difference at the terminal time:
  \begin{equation}\label{eq:FD1}
    \hatXderI_{mj}:=
    \begin{cases}
    \dfrac{x_j(t_{m+1}) - x_j(t_m)}{h}, & m = 0,\ldots,N-1,\\[2ex]
    \dfrac{x_j(t_N) - x_j(t_{N-1})}{h}, & m = N.
    \end{cases}
  \end{equation}
  For $N \geq 2$, the second-order finite difference is defined entrywise by taking central differences in the interior and second-order one-sided differences at the two endpoints:
  \begin{equation} \label{eq:FD2}
    \hatXderI_{mj}:=
    \begin{cases}
    \dfrac{-3x_j(t_0) + 4x_j(t_1) - x_j(t_2)}{2h}, & m = 0,\\[2ex]
    \dfrac{x_j(t_{m+1}) - x_j(t_{m-1})}{2h}, & m = 1,\ldots,N-1,\\[2ex]
    \dfrac{3x_j(t_N) - 4x_j(t_{N-1}) + x_j(t_{N-2})}{2h}, & m = N.
    \end{cases}
  \end{equation}
\end{definition}
Both schemes are standard choices for approximating the first derivative, see, e.g., \cite[Chapter~1]{leveque2007finite}. In particular, scheme \eqref{eq:FD2} is the default option and scheme \eqref{eq:FD1} is the first-order option in PySINDy~\cite{Kaptanoglu2022PySINDy} when approximating the derivative via finite-difference schemes.
Under the additional regularity assumptions below, these finite-difference schemes satisfy the following consistency estimates, resulting in explicit convergence rates for the regularized SINDy solution and the estimated vector field.

\begin{proposition}[Finite-difference consistency and convergence rates]\label{prop:fd_consistency}
  Assume the setting of Theorem~\ref{thm:conv_of_reg_sindy}.
  \begin{enumerate}[label=(\roman*)]
    \item Let $x \in C^2([0,T],\mathbb{R}^d)$ and let $\hatXderI$ be given by \eqref{eq:FD1}. Then, for every $N\geq 1$ and $j\in\{1,\ldots,d\}$,
    \[
      \Epsilonj \leq \frac{T}{2N}\big\|\xderII_j\big\|_{\infty}.
    \]
    Consequently, for every $N\geq N_0$, $\lambda\geq 0$ and $j\in\{1,\ldots,d\}$,
    \begin{align*}
      \big\|\hatXiNjlam-\Xistari{j}\big\|_2&\leq \frac{\sqrt{k}}{\lambda_{\min}(G)}\Big(\frac{2T^2C_\theta\|\xderII_j\|_{\infty}}{N}+\lambda\Big), \ \text{and}\\
      \big\|\hatflam(x(\cdot))-f(x(\cdot))\big\|_{\infty}&\leq \frac{kC_\theta}{\lambda_{\min}(G)}\Big(\frac{2T^2C_\theta\|\xderII\|_{\infty}}{N}+\lambda\Big)=O\big(N^{-1}+\lambda\big).
    \end{align*}
    \item Let $x \in C^3([0,T],\mathbb{R}^d)$ and let $\hatXderI$ be given by \eqref{eq:FD2}. Then, for every $N\geq 2$ and $j\in\{1,\ldots,d\}$,
\[\Epsilonj \leq \frac{T^2}{N^2}\big\|\xderIII_j\big\|_{\infty}.
    \]
    Consequently, for every $N\geq \max\{N_0,2\}$, $\lambda\geq 0$ and $j\in\{1,\ldots,d\}$,
\begin{align*}
\big\|\hatXiNjlam-\Xistari{j}\big\|_2&\leq \frac{\sqrt{k}}{\lambda_{\min}(G)}\Big(\frac{4T^3C_\theta\|\xderIII_j\|_{\infty}}{N^2}+\lambda\Big), \ \text{and}\\
\big\|\hatflam(x(\cdot))-f(x(\cdot))\big\|_{\infty}&\leq \frac{kC_\theta}{\lambda_{\min}(G)}\Big(\frac{4T^3C_\theta\|\xderIII\|_{\infty}}{N^2}+\lambda\Big)=O\big(N^{-2}+\lambda\big).
\end{align*}
\end{enumerate}
\end{proposition}

\noindent For a proof, we refer to Section~\ref{subsec:proof_of_fd_consistency}. Remark~\ref{rem:regularity_from_library} shows that standard choices of library functions, like polynomial or trigonometric functions, imply the additional regularity of $x$ required in Proposition~\ref{prop:fd_consistency}.

\begin{remark}
\label{rem:regularity_from_library}
   Assume every library function $\theta_i$ is the restriction to $K$ of a function $g_i$ in $C^2(\R^d,\R)$. By Assumption~\ref{assump:exactrep},
  \begin{equation}
      \label{eq:ass4_identity}
      \xderIj(t)=\inner{\Xistari{j}}{\Theta(x(t))}=\sum_{i=1}^k \Xistarij\,\theta_i(x(t)),
    \quad \text{for} \  t\in[0,T],\ j\in\{1,\ldots,d\}.
  \end{equation}
 Since $x\in C^1([0,T],\R^d)$ by Assumption~\ref{assump:cont} and $\theta_i(x(t))=g_i(x(t))$ for all $t\in[0,T]$, the chain rule gives $\theta_i(x(\cdot))\in C^1([0,T],\R)$ and thus $x\in C^2([0,T],\R)$ by \eqref{eq:ass4_identity}. Applying the chain rule and \eqref{eq:ass4_identity} once more ensures $x\in C^3([0,T],\R)$, so the additional regularity of $x$ required in Proposition~\ref{prop:fd_consistency} is satisfied.
\end{remark}

While $\Epsilon$ is determined by the approximation scheme, $\lambda$ remains a free parameter one can choose to obtain an appropriate regularization. Positive $\lambda$ is generally desired in order to obtain a sparse solution. Proposition~\ref{prop:fd_consistency} shows that $\lambda$ of order $N^{-1}$ for scheme \eqref{eq:FD1} and $\lambda$ of order $N^{-2}$ for scheme \eqref{eq:FD2}, respectively, is the largest regularization for which the bounds of Proposition~\ref{prop:fd_consistency} keep the convergence rate. The following example illustrates why allowing the regularization parameter to vanish in the limit $N\to\infty$ matters: even for exact derivatives, a fixed positive $\lambda$ in the objective of \eqref{eq:regsindy_problem} can prevent convergence to the underlying vector field.

\begin{example}[The role of vanishing regularization]\label{ex:counterexample}
  Let $x(t)=5t+10t^2$ for $t\in [0,1]$, so $x$ is strictly increasing on $[0,1]$, $x\in C^1([0,1],\R)$, and $K=[0,15]$. Hence, its inverse $x^{-1}\colon K\to[0,1]$ exists and we can define the vector field on $K$ via $f(z):=5+20\,x^{-1}(z)$ so that $f(x(t))=5+20 t$. Similarly, choose two different libraries $\Theta_1$, $\Theta_2$ so that $\Theta_1(x(t))= (1, t)$ and $\Theta_2(x(t))= \big(1,10^{-10}t\big)$. Then, $x$ is the unique solution of the ODE
  \[
    \xderI(t)= f(x(t))=5+20 t,\qquad t\in[0,1],
  \]
  with initial condition $x(0)=0$. Assumptions~\ref{assump:cont}--\ref{assump:exactrep} are satisfied by both libraries. The true coefficients are given by $(5,20)$ for $\Theta_1$, and $(5,20\times 10^{10})$ for $\Theta_2$, respectively. Figure~\ref{fig:vectorfield_failure} displays the estimated vector fields for different choices of $\lambda>0$ for both libraries, compared to the underlying vector field.
  \begin{figure}[ht!]
    \centering
    \begin{subfigure}[t]{0.49\linewidth}
    \centering
    \captionsetup{position=top, font=small, margin={0.1111\linewidth,0pt}, justification=centering, singlelinecheck=false, oneside}
    \caption{Estimated vector fields with~$\Theta_1$}
    \label{fig:library1}
    \includegraphics[page=1,width=\linewidth]{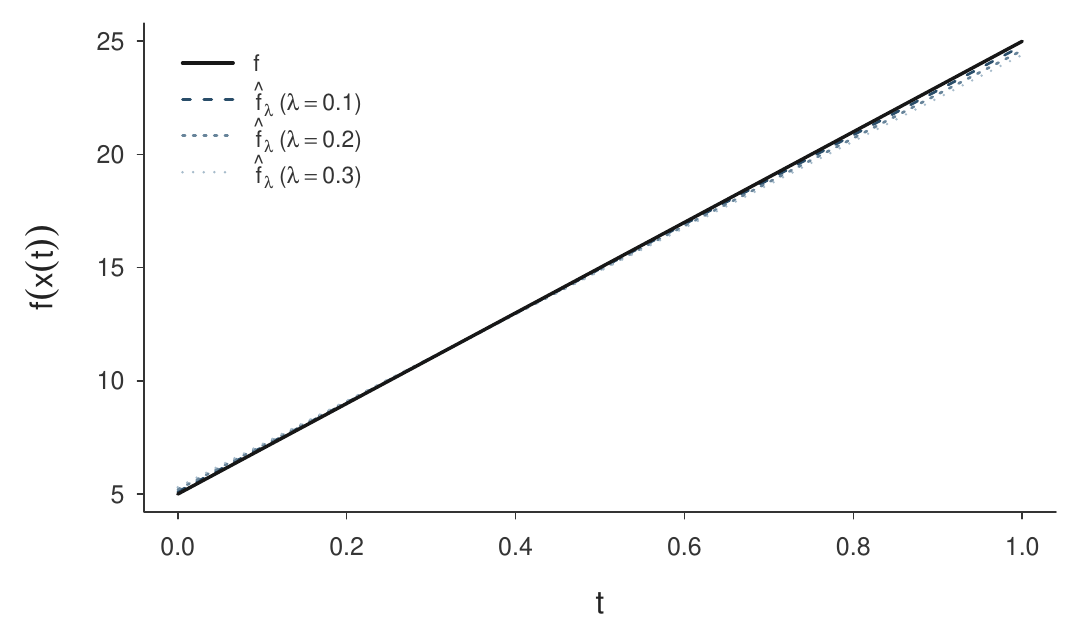}
    \end{subfigure}
    \hfill
    \begin{subfigure}[t]{0.49\linewidth}
    \centering
    \captionsetup{position=top, font=small, margin={0.1111\linewidth,0pt}, justification=centering, singlelinecheck=false, oneside}
    \caption{Estimated vector fields with~$\Theta_2$}
    \label{fig:library2}
    \includegraphics[page=1,width=\linewidth]{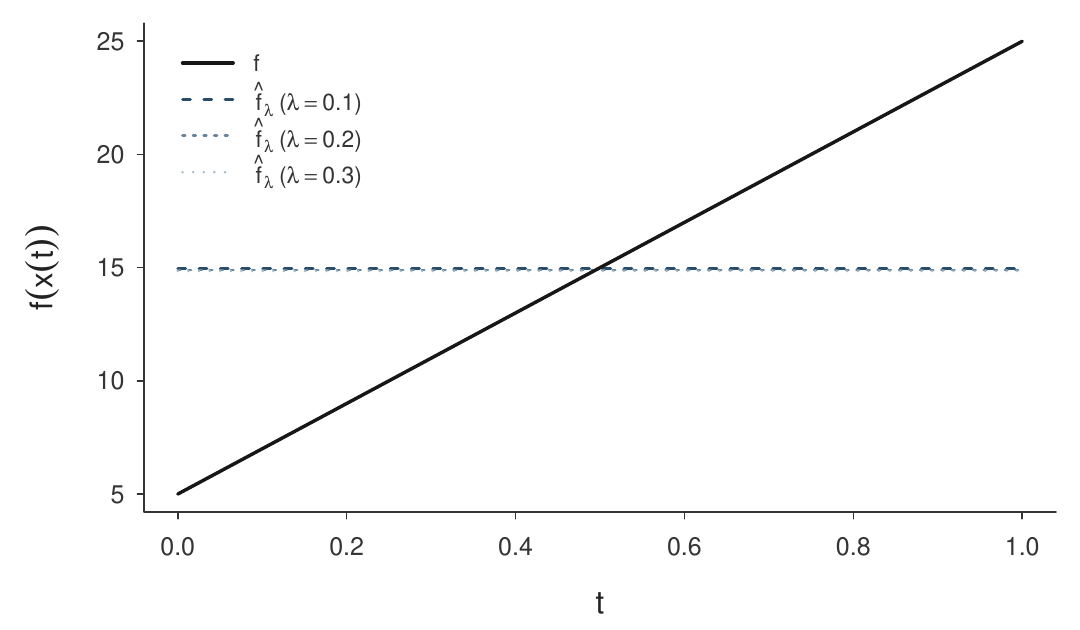}
    \end{subfigure}
    \caption{Vector field $f(x(t))=5+20t$ (solid black) and estimated vector fields $\hat f_\lambda(x(t))$ (dashed blue) for three regularization parameters $\lambda=\{0.1,0.2,0.3\}$. In \subref{fig:library1}, estimated vector fields are computed using the library $\Theta_1(x(t))=(1,t)$. In \subref{fig:library2}, estimated vector fields are computed using the library $\Theta_2(x(t))=(1,10^{-10}t)$. All vector fields are evaluated along the observed trajectory for $t\in[0,1]$.}
    \label{fig:vectorfield_failure}
  \end{figure}
  
For library $\Theta_1$, the true linear term $t$ is dropped for $\lambda \geq \tfrac{20}{3}$. Hence, both coefficients stay active for the three choices of $\lambda$. For library $\Theta_2$, the linear term is dropped already if $\lambda\geq 3.33\times 10^{-10}$, although both libraries describe the same functions up to scaling. The estimated vector field $\hatflam(x(t))$ thus converges uniformly on $[0,1]$ to
  \[
     \hat f_{\lambda}(x(t)):=15-\tfrac{\lambda}{2} \quad  \text{for} \ \lambda\in\big[3.33\times 10^{-10},30\big),
  \]
  while $f(x(t))$ is linear in $t$. Consequently, the approximation error is
  \[
    \hat f_{\lambda}(x(t))-f(x(t))=10-\tfrac{\lambda}{2}-20t,
  \]
  which results in
  \[
     \big\|\hat f_{\lambda}(x(\cdot))-f(x(\cdot))\big\|_{\infty}=10+\tfrac{\lambda}{2}.
  \]
  By the reverse triangle inequality,
  \[
    \Big|\big\|\hatflam(x(\cdot))-f(x(\cdot))\big\|_{\infty}-10-\tfrac{\lambda}{2}\Big|\leq \big\|\hatflam(x(\cdot))-\hat f_{\lambda}(x(\cdot))\big\|_{\infty} \xrightarrow{N\to\infty} 0.
  \]
  Hence, $\big\|\hatflam(x(\cdot))-f(x(\cdot))\big\|_{\infty}\to 10+\tfrac{\lambda}{2}$ as $N\to\infty$ for $\lambda\in\big[3.33\times 10^{-10},30\big)$.  Figure~\ref{fig:vector_field_convergence} illustrates that this does not contradict Theorem~\ref{thm:conv_of_reg_sindy}: Choosing $\lambda<3.33\times 10^{-10}$ results in eventual recovery of the underlying vector field up to the usual regularization error.
  \begin{figure}[ht!]
    \centering
    \hspace*{0.1111\linewidth}%
    \parbox{0.8889\linewidth}{%
    \centering\normalsize Estimated vector fields with~$\Theta_2$~for different values of~$\lambda$}\par
    \vspace{0.4em}
    \includegraphics[page=2,width=0.6\linewidth]{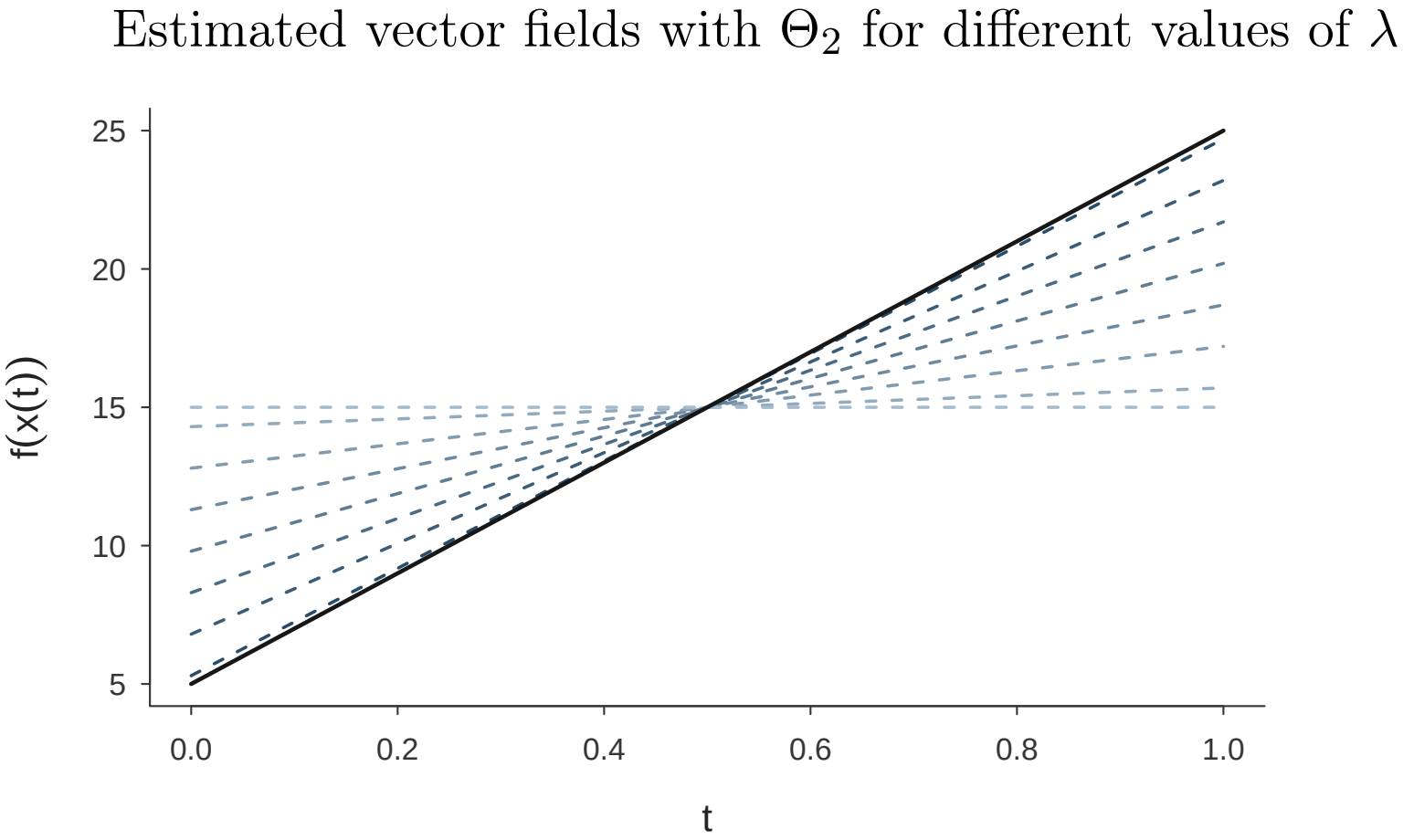}
    \caption{Vector field $f(x(t))=5+20t$ (solid black) and estimated vector fields $\hat f_\lambda(x(t))$ (dashed blue), computed using the library $\Theta_2(x(t))=(1,10^{-10}t)$ and evaluated along the observed trajectory for $t\in[0,1]$. The eight equally spaced regularization parameters range from $\lambda=10\times10^{-12}$ (dark blue) to $\lambda=3.6\times 10^{-10}$ (light blue).}
    \label{fig:vector_field_convergence}
  \end{figure}
\end{example}

Hence, vector field convergence in Theorem~\ref{thm:conv_of_reg_sindy} can in general only be guaranteed if we let $\lambda\to 0$. For a fixed positive $\lambda>0$, one can find a library scaling such that a true term in the underlying vector field is dropped. This is in line with the bound \eqref{eq:lasso_fd_bound}: even if $\Epsilon=0$, the obtained bound is still of order $\lambda$ so a bias can occur. As the following remark shows, the SINDy Algorithm~\ref{algo:STLSQ} is also sensitive to library scaling, but in the opposite direction.

\begin{remark}[Comparison to Algorithm~\ref{algo:STLSQ}]
\label{rem:relation_to_stlsq}
In Example~\ref{ex:counterexample}, Algorithm~\ref{algo:STLSQ} recovers the true coefficients. With exact derivatives, the least-squares fit in the first step already returns $\hatXiN=\Xistar$, cf.~Section~\ref{subsubsec:no_exact_recovery}, which are $(5,20)$ for $\Theta_1$ and $\big(5,20\times 10^{10}\big)$ for $\Theta_2$. In both cases, the smallest coefficient in absolute value is $5$, so every admissible threshold $\alpha\leq 5$ keeps both terms, and Algorithm~\ref{algo:STLSQ} recovers the underlying vector field exactly.

However, a slight modification of the library changes this conclusion. Consider, for example, the scaled-up library $\Theta_3(x(t))=\big(1,10^{10}t\big)$. Then, the least-squares fit in the first step returns the coefficients $\big(5,20\times 10^{-10}\big)$, so every threshold $\alpha>20\times 10^{-10}$ removes the linear term in the first thresholding step. Refitting on the constant term alone gives the mean of $5+20t_m$ over the grid, which equals $15$ for every $N$ as $T=1$. Hence, for all $20\times 10^{-10}<\alpha\leq 5$, Algorithm~\ref{algo:STLSQ} returns $(15,0)$, the estimated vector field is the constant $15$, and the resulting approximation error is $\sup_{t\in[0,1]}|10-20t|=10$. Thus, while regularized SINDy drops the true linear term when the library function is scaled down, Algorithm~\ref{algo:STLSQ} drops it when the library function is scaled up.
\end{remark}

Empirical column normalization can remove the dependence on arbitrary constant column rescalings, but it does not ensure correct selection of coefficients. As Example~\ref{ex:column_normalization} shows, normalizing the columns can still cause incorrect term selection and even enlarge the approximation error for arbitrarily small $\lambda>0$.

\begin{example}
\label{ex:column_normalization}
Let $x(t)=20t-\tfrac52t^2$ for $t\in[0,1]$. Then $x\in C^1([0,1],\R)$, $x$ is strictly increasing on $[0,1]$, and $K=[0,\tfrac{35}2]$. Since its inverse exists, choose the library $\Theta$ on $K$ such that $\Theta(x(t))=(1,t,t^2)$ and let $f(x(t))=20-5t$. Then, $x$ is the unique solution of
  \[
    \xderI(t)= f(x(t))=20-5t,\qquad t\in[0,1],
  \]
  with initial condition $x(0)=0$. Assumptions~\ref{assump:cont}--\ref{assump:exactrep} are satisfied by the above ODE  with $\Xi^*=(20,-5,0)$. Under the assumption that exact derivatives are observed, solving regularized SINDy (without additional normalization) as in~\eqref{eq:regsindy_problem} results in convergence of the estimated vector field $\hatflam(x(t))$ to
\[
20-7.5\, \lambda+(24\lambda-5)t-15\lambda t^2 \quad  \text{for} \ \lambda\in\big(0,\tfrac{5}{24}\big),
\]
uniformly on $[0,1]$.
Consequently, regularized SINDy selects the wrong support and the approximation error is
\[
\big\|\hatflam(x(\cdot))-f(x(\cdot))\big\|_\infty\xrightarrow{N\to\infty}7.5\,\lambda.\]
  Now, let $N\geq N_0$ and let $\big((G_N)_{ii}\big)^{1/2}>0$ be the empirical column norm of the $i$-th column of $\Theta(X)$. Dividing the $i$-th column of $\Theta(X)$ by $\big((G_N)_{ii}\big)^{1/2}$, solving \eqref{eq:regsindy_problem}, and rescaling the coefficients back to the original library gives
  \begin{equation}
  \label{eq:normalized_SINDy}
    \tildeXiNjlam:=\Amvegj\big\{h\big\|\hatXderj - \Theta(X)\E{j}\big\|_2^2 + \lambda\sum_{i=1}^k \big((G_N)_{ii}\big)^{1/2}|\Xiij|\big\}.
  \end{equation}
  Compared with \eqref{eq:regsindy_problem}, each coefficient is thus penalized with the weight $\big((G_N)_{ii}\big)^{1/2}$. The estimated vector field $\tildeflam(z):=\inner{\tildeXiNjlam}{\Theta(z)}, z\in K,$ converges uniformly on $[0,1]$ as $N\to\infty$ to
  \[
    20 - 8.18\,\lambda + (33.18\,\lambda - 5)\,t - 26.71\,\lambda\,t^2 \quad  \text{for} \ \lambda \in (0,\ 0.15).
  \]
  Hence, calculating the approximation error gives
  \[
    \big\|\widetilde{f}^N_\lambda(x(\cdot))-f(x(\cdot))\big\|_\infty\xrightarrow{N\to\infty}8.18\,\lambda .
  \]
  Consequently, for every fixed $\lambda\in(0,\ 0.15)$ and all sufficiently large $N$, both estimators contain the term $t^2$ with a negative coefficient. Irrespective of the applied column normalization, regularized SINDy thus selects the wrong support for arbitrarily small $\lambda>0$. In particular, normalization even increases the coefficient of $t^2$ from $15\lambda$ to $26.71\lambda$ in absolute value, and the vector-field error from $7.5\,\lambda$ to $8.18\,\lambda$.
\end{example}
In Section~\ref{subsubsec:normalized_convergence}, we show that for $\lambda(N)\to 0$ as $N\to\infty$, the estimated vector field using the column-normalized estimator $\tildeXiNjlam$ in \eqref{eq:normalized_SINDy} converges to the true vector field.

\section{Necessity of assumptions}
\label{sec:supplementary_remarks}
We first show that the convergence statements have to be restricted to the observed trajectory.
As Lemma~\ref{lem:vector_field_uniqueness} verifies, without additional assumptions, one observed trajectory can only uniquely determine a vector field on $K$.

\begin{lemma}\label{lem:vector_field_uniqueness}
  Let an ODE be given by \eqref{eq:ODE} and let \ref{assump:cont} hold. Then, for every $\tilde f\colon\mathbb{R}^d\to\mathbb{R}^d$, the following statements are equivalent:
  \begin{enumerate}[label=(\roman*)]
    \item $\xderI(t)= \tilde f\big(x(t)\big)\ \ \text{for all }t\in [0,T]$,
    \item $\tilde f|_K=f|_K$.
  \end{enumerate}
\end{lemma}

\begin{proof}
  $(i)\Rightarrow (ii)$: Let $z\in K$. By definition of $K$ there exists $t\in [0,T]$ such that $x(t)=z$. By $(i)$ and the assumption on $f$,
  \[
    \xderI(t)=f\big(x(t)\big)=f(z)\quad\text{and}\quad\xderI(t)=\tilde f\big(x(t)\big)=\tilde f(z).
  \]
  Therefore $f(z)=\tilde f(z)$. Since $z\in K$ was arbitrary, we conclude $f|_K=\tilde f|_K$.

  $(ii)\Rightarrow (i)$: Let $t\in[0,T]$. Since $x(t)\in K$, $(ii)$ gives $\tilde f\big(x(t)\big)=f\big(x(t)\big)=\xderI(t)$. Since $t\in[0,T]$ was arbitrary, we conclude $\xderI(t)=\tilde f\big(x(t)\big)$ for all $t\in[0,T]$.
\end{proof}
Hence, convergence to $f$ can only be claimed on the observed trajectory. Let us briefly discuss the role of Assumptions~\ref{assump:cont} and \ref{assump:lib fn}. Since we estimate $f$ from observations $x(t_m)$ of an ODE solution, it is natural to assume that $x$ solves the ODE \eqref{eq:ODE} at every $t\in[0,T]$. Existence of the derivative $\xderI$ for all $t\in[0,T]$ with the one-sided limits thus follows immediately. We note that continuity of $\xderI$ is automatic under Assumptions~\ref{assump:lib fn} and \ref{assump:exactrep} as $\xderIj(t)=\inner{\Xistari{j}}{\Theta(x(t))}$ for each $j\in\{1,\ldots,d\}$.

Together with Assumption~\ref{assump:cont}, Assumption~\ref{assump:lib fn} guarantees that the products $\theta_i(x(t))\theta_l(x(t))$ are Riemann integrable, so that the Gram matrix $G$ is well defined as the limit of the empirical Gram matrix $G_N$. 

Assumption~\ref{assump:gram} ensures that the library functions evaluated at the solution trajectory are linearly independent.

\begin{remark}
\label{rem:Linear_independence_of_lib_fcts}
  For any $c\in\mathbb{R}^k$, by linearity of the Riemann integral, it holds that
  \begin{align*}
    c^\top G c&=\sum_{i=1}^k\sum_{l=1}^k c_i G_{i,l}c_l
    = \sum_{i=1}^k\sum_{l=1}^k c_ic_l \int_0^T\theta_i(x(t))\theta_l(x(t))\ddt
    = \int_0^T \inner{c}{\Theta(x(t))}^2\ddt.
  \end{align*}
  If $\theta_i$ were not linearly independent, there would exist $c\in\mathbb{R}^k\setminus\{0\}$ such that
  \[
    \inner{c}{\Theta(x(t))}=0 \quad \text{for all} \ t\in[0,T].
  \]
  But then, $c^\top G c=0,$ which contradicts \ref{assump:gram}, since
  \[
    c^\top Gc>0
    \qquad\text{for all }c\in\mathbb{R}^k\setminus\{0\}.
  \]
\end{remark}

As Example \eqref{ex:ass3_stronger_than_independent_library} shows, Assumption~\ref{assump:gram} is stronger than only demanding linear independence of the defining functions on $\R^d$.

\begin{example}
\label{ex:ass3_stronger_than_independent_library}
  Let $d=2$. Consider ODE \eqref{eq:ODE} with constant vector field $f(z)=(1,1)$ for all $z$ and initial condition given by $x(0)=(0,0)$.
  Then, its unique solution is
  \[
    x(t)= (x_1(t),x_2(t)) = (t,t) \quad \text{for} \  t\in[0,T],
  \]
 and $K=\{(t,t):t\in[0,T]\}$. For $z\in K$, choose the library $\Theta=(\theta_1,\theta_2)\colon K\to\R^2$ with
  \[
     \theta_1(z)=z_1,\quad\theta_2(z)=z_2.
  \]
  Along the solution trajectory, we obtain
  \[
    \theta_1(x(t))-\theta_2(x(t))=t-t=0.
  \]
  Hence, $\theta_1$ and $\theta_2$ are linearly dependent on $K\subseteq\R^2$, even though $z\to z_1$ and $z\to z_2$ define linearly independent functions on $\mathbb{R}^2$. Equivalently (cf.~Remark~\ref{rem:Linear_independence_of_lib_fcts}),
  \[
    G_{i,l}=\int_0^T\theta_i(x(t))\theta_l(x(t))\ddt
    = \int_0^Tt^2\ddt
    =\frac{T^3}{3} \quad \text{for all} \ \ i,l\in\{1,2\},
  \]
  thus
  \[
    G=\frac{T^3}{3}
    \begin{pmatrix}
    1 & 1\\
    1 & 1
    \end{pmatrix}
  \]
  is singular, and Assumption~\ref{assump:gram} fails.
\end{example}

Hence, Assumption~\ref{assump:gram} can be interpreted as requiring the trajectory to be sufficiently rich to distinguish the selected library functions along the observed path. In particular, together with Remark~\ref{rem:Linear_independence_of_lib_fcts}, Assumption~\ref{assump:gram} implies that $\Xi^*$ in Assumption~\ref{assump:exactrep} is unique.

\begin{remark}
  Let Assumption~\ref{assump:gram} hold and suppose there exist two matrices $\Xi^*,\Xi^{**}\in\mathbb{R}^{k\times d}$ that both satisfy Assumption~\ref{assump:exactrep}. Let $\Delta:=\Xi^*-\Xi^{**}$ and let $j\in\{1,\ldots,d\}$. Then, by Assumption~\ref{assump:exactrep},
  \[
    \sum_{i=1}^k \Delta_{ij}\theta_i(x(t))=\inner{\Delta_{\cdot j}}{\Theta(x(t))}= \xderIj(t)-\xderIj(t)=0 \quad \text{for all}\quad  t\in [0,T].
  \]
  Hence, by Remark~\ref{rem:Linear_independence_of_lib_fcts}, $\Delta_{\cdot j}=0$ and since $j\in\{1,\ldots,d\}$ was arbitrary, we obtain $\Xi^*=\Xi^{**}$.
\end{remark}

If Assumption~\ref{assump:exactrep} does not hold, continuity of $\xderI$ is not automatic and needs to be assumed separately as in \ref{assump:cont}. Since $f$ is no longer a linear combination of library functions anymore, Example~\ref{ex:cubicterm} shows that the approximation error does not vanish as $N\to\infty$ anymore.

\begin{example}
\label{ex:cubicterm}
  Let $x(t)=t+\tfrac14\,t^4$ for $t\in [0,1].$ Then $x$ is strictly increasing on $[0,1]$, $x\in C^1([0,1],\R)$, and $K=[0,\tfrac54]$. On $K$, choose the library $\Theta$ such that $\Theta(x(t))=(1,t,t^2)$ and let $f(x(t))=1+t^3$. Then, $x$ is the unique solution of
  \[
    \xderI(t)= f(x(t))=1+t^3,\qquad t\in[0,1],
  \]
  with initial condition $x(0)=0$. In this setup, Assumptions~\ref{assump:cont}--\ref{assump:gram} hold while Assumption~\ref{assump:exactrep} is violated as $f(x(t))$ is not a polynomial of degree at most two. Let $\lambda=0$ and $E=\mathbf{0}$. Since $\xderI$ is continuous, the estimated vector field $\hatflam(x(t))$ converges uniformly on $[0,1]$ to $\hat f_{\lambda}(x(t)):=\tfrac{21}{20}-\tfrac{3}{5}t+\tfrac{3}{2}t^2$. Comparing the limit to the true vector field, we obtain
  \[
    \hat f_{\lambda}(x(t))-f(x(t))=-t^3+\tfrac{3}{2}t^2-\tfrac{3}{5}t+\tfrac1{20},
  \]
  which results in the approximation error
  \[
    \big\|\hat f_{\lambda}(x(\cdot))-f(x(\cdot))\big\|_{\infty}=\tfrac{1}{20}.
  \]
  By the reverse triangle inequality,
  \[
     \Big|\big\|\hatflam(x(\cdot))-f(x(\cdot))\big\|_{\infty}-\tfrac{1}{20}\Big|\leq \big\|\hatflam(x(\cdot))-\hat f_{\lambda}(x(\cdot))\big\|_{\infty} \xrightarrow{N\to\infty} 0,
  \]
  thus $\big\|\hatflam(x(\cdot))-f(x(\cdot))\big\|_{\infty}\to \tfrac{1}{20}$ as $N\to\infty$. Hence, the missing cubic term in the library is partially compensated by the constant, linear and quadratic terms, but the error along the trajectory converges to $\tfrac1{20}>0$, and more data cannot remove it.
\end{example}
We show in Section~\ref{subsubsec:library_projection} that the limit of the estimated vector field is not arbitrary, but given by the orthogonal projection of $f$ onto the span of library functions.

\section{Proofs}\label{sec:proofs}
In this section, we prove the results of Section~\ref{sec:main_results} and provide possible generalizations of the proofs. 
\subsection{Proof of Theorem~\ref{thm:conv_of_reg_sindy}}\label{subsec:proof_of_sindy_convergence}

Fix $j\in\{1,\ldots,d\}$. For $N\geq1$, let $G_N\in\R^{k\times k}$ be the empirical Gram matrix from \eqref{eq:empirical_Gram}. We first show there exists $N_0\in\mathbb{N}$ such that $G_N$ is positive definite, and thus $\Theta(X)$ has full column rank, for every $N \geq N_0$. Its $(i,l)$-th entry is given by
\[
  (G_N)_{i,l}= h\sum_{m=0}^N\theta_i(x(t_m))\,\theta_l(x(t_m)).
\]
By Assumptions~\ref{assump:cont} and~\ref{assump:lib fn}, the composition $\theta_i(x(t))$ is continuous on $[0,T]$ and thus Riemann integrable. Convergence of equidistant Riemann sums for continuous integrands gives
\[
  h \sum_{m=0}^{N-1}
  \theta_i(x(t_m))\,\theta_l(x(t_m))
  \xrightarrow{N\to\infty}
  \int_0^T\theta_i(x(t))\,\theta_l(x(t))\ddt = G_{i,l}.
\]

Since $h\theta_i(x(T))\theta_l(x(T))\leq hC_\theta^2\to 0$ as $N\to\infty$, the additional endpoint term in $G_N$ does not affect the limit.
Therefore, $G_N$ converges to $G$ entrywise and hence in any matrix norm. In particular,
\begin{equation}\label{eq:gram_convergence}
  \|G_N-G\|_2\to0
  \quad\text{as}\ N\to\infty.
\end{equation}
By construction, both $G_N$ and $G$ are symmetric and thus have real-valued eigenvalues. Additionally, by Assumption~\ref{assump:gram}, $\lambda_{\min}(G)>0$.
Hence, due to \eqref{eq:gram_convergence}, there exists $N_0\in\mathbb{N}$ such that
\begin{equation}\label{eq:GN-G_bound}
  \|G_N-G\|_2<\tfrac12\lambda_{\min}(G)
  \quad\text{for all }N\geq N_0.
\end{equation}
Weyl's inequalities \cite[Theorem 4.3.1]{Horn_Johnson_2012} for symmetric matrices, with eigenvalues ordered as $\lambda_1\leq\cdots\leq\lambda_k$, imply 
\[
  |\lambda_r(G_N)-\lambda_r(G)|
  \leq \|G_N-G\|_2
  \quad \text{for} \ r\in\{1,\ldots,k\}.
\]
In particular, applied to the smallest eigenvalue $\lambda_{\min}$, we obtain
\[
  \lambda_{\min}(G_N) \geq \lambda_{\min}(G)-\|G_N-G\|_2.
\]
Therefore, together with \eqref{eq:GN-G_bound},
\[
  \lambda_{\min}(G_N)> \tfrac{1}{2}\lambda_{\min}(G)>0 \quad\text{for all }N\geq N_0.
\]
Hence, for every $N\geq N_0$, $G_N$ is positive definite and therefore invertible. Consequently, its inverse is also symmetric and positive definite with eigenvalues that are the reciprocals of the eigenvalues of $G_N$, which gives
\begin{equation}\label{eq:GN_bound_inverse}
  \|G_N^{-1}\|_2
  = \lambda_{\max}(G_N^{-1})
  =\frac{1}{\lambda_{\min}(G_N)}
  < \frac{2}{\lambda_{\min}(G)}.
\end{equation}
For $N \geq N_0$ and $\lambda\geq 0$, let $\hatXiNjlam$ be the regularized SINDy solution from Definition~\ref{deff:SINDy_setup}.  Since
\begin{align*}
  h\big\|\hatXderj - \Theta(X)\E{j}\big\|_2^2&= h\inner{\Theta(X)\E{j}}{\Theta(X)\E{j}}-2h\inner{\Theta(X)\E{j}}{\hatXderj}+h\inner{\hatXderj}{\hatXderj},
\end{align*}
where $h\inner{\hatXderj}{\hatXderj}$ is independent of $\E{j}$, and
\[
  h\inner{\Theta(X)\E{j}}{\Theta(X)\E{j}}=\inner{\E{j}}{G_N\E{j}}\geq\lambda_{\min}(G_N)\|\E{j}\|_2^2,
\]
the quadratic part of the objective in \eqref{eq:regsindy_problem} is strictly convex and coercive as $\lambda_{\min}(G_N)>0$ for every $N\geq N_0$. Adding the convex and nonnegative penalty $\lambda\|\E{j}\|_{1}$ preserves these properties. Hence, $\hatXiNjlam$ exists and is unique for every $N\geq N_0$ and every $\lambda\geq0$.

It remains to show \eqref{eq:lasso_fd_bound}. Fix $N \geq N_0$ and $\lambda \geq 0$. By the first-order optimality condition for \eqref{eq:regsindy_problem}, there exists $z\in\R^k$ with $z_i=\operatorname{sign}\big(\hatXiNijlam\big)$ if $\hatXiNijlam\neq0$ and $z_i\in[-1,1]$ otherwise such that
\[
  2h\Theta(X)^\top\big(\Theta(X)\hatXiNjlam - \hatXderj\big) + \lambda z = 0.
\]
By Assumption~\ref{assump:exactrep}, $\xderIj(t)=\inner{\Xistari{j}}{\Theta(x(t))}$ for all $t\in[0,T]$. Evaluating this identity at the observed points $t_m$ gives
\begin{equation}
\label{eq:ass4_matrix_representation}
    \XderIj=\Theta(X)\Xistari{j}
\end{equation}
and therefore $\hatXderj = \XderIj + \Ej = \Theta(X)\Xistari{j} + \Ej$. Introducing the matrix 
\begin{equation}
\label{eq:R_N}
    \RN := h\Theta(X)^\top E \in\mathbb{R}^{k\times d},
\end{equation} 
the first-order optimality condition thus reads as
\begin{equation}\label{eq:first_order_conditions_proof}
  2G_N\big(\hatXiNjlam - \Xistari{j}\big) - 2\RNj + \lambda z = 0.
\end{equation}
Since $G_N$ is invertible,
\begin{equation}\label{eq:regsindy_identity}
  \hatXiNjlam-\Xistari{j} = G_N^{-1}\big(\RNj - \tfrac{\lambda}{2}z\big).
\end{equation}
By definition of $z$, it holds that
\begin{equation}\label{eq:zj_bound}
  \|z\|_2 \leq \sqrt{k}.
\end{equation}
Further, the $(i,j)$-th entry of $R_N$ is
\[
  \RNij = h\sum_{m=0}^{N}\theta_i(x(t_m))\,E_{mj}.
\]
By Assumptions~\ref{assump:cont} and \ref{assump:lib fn}, $|\theta_i(x(t_m))| \leq C_\theta$. For $1\leq p<\infty$, Hölder’s inequality gives
\begin{equation}
\label{eq:Hoelder}
  \sum_{m=0}^{N}|E_{mj}|
\leq (N+1)^{1-1/p} \bigg(\sum_{m=0}^{N}|E_{mj}|^p\bigg)^{1/p}
=(N+1)\bigg(\frac1{N+1}\sum_{m=0}^{N}|E_{mj}|^p\bigg)^{1/p}
\leq (N+1)\Epsilonj.
\end{equation}
For $p=\infty$, the same conclusion follows directly from
\[
  \sum_{m=0}^{N}|E_{mj}| \leq (N+1)\Epsiloninfj.
\]
Therefore, for every $p\in[1,\infty]$,
\[
  \begin{aligned}
  |\RNij|
  &\leq h C_\theta\sum_{m=0}^{N}|E_{mj}|
  \leq h(N+1)C_\theta\Epsilonj\leq 2TC_\theta\Epsilonj.
  \end{aligned}
\]
Consequently,
\begin{equation}\label{eq:RN_bound}
  \|\RNj\|_2 \leq 2\,T\,C_\theta\,\Epsilonj\sqrt{k} .
\end{equation}

Finally, applying the obtained bounds \eqref{eq:GN_bound_inverse}, \eqref{eq:zj_bound} and \eqref{eq:RN_bound} as well as using the triangle inequality, \eqref{eq:regsindy_identity} becomes
\begin{align}
  \big\|\hatXiNjlam-\Xistari{j}\big\|_2 &= \big\|G_N^{-1}\big(\RNj - \tfrac{\lambda}{2}z\big)\big\|_2 \notag \\
  &\leq \big\|G_N^{-1}\big\|_2\,\big(\big\|\RNj\big\|_2 + \tfrac{\lambda}{2}\big\|z\big\|_2\big)\notag \\
  &\leq \frac{2}{\lambda_{\min}(G)}\bigg(2\,T\,C_\theta\,\Epsilonj\sqrt{k} + \frac{\lambda}{2}\sqrt{k}\bigg)
  = \frac{\sqrt{k}}{\lambda_{\min}(G)}\big(4\,T\,C_\theta\,\Epsilonj + \lambda\big),
  \label{eq:Xi_bound_final}
\end{align}
completing the proof of \eqref{eq:lasso_fd_bound}. For the final part, since  $\lambda=\lambda(N)\to 0$ and $\Epsilonj\to 0$ for $N\to\infty$, one has
\[
  \big\|\hatXiNjlam-\Xistari{j}\big\|_2\longrightarrow 0 \quad \text{as} \ \ N\to\infty.
\]
Lastly, let $\hatfilam{j}$ be the estimated vector field from Definition~\ref{deff:SINDy_setup}. Using Assumption~\ref{assump:exactrep} and the Cauchy--Schwarz inequality,
\[
  \big|\hatfilam{j}(x(t))-\fjstar(x(t))\big|=\big|\inner{\hatXiNjlam-\Xistari{j}}{\Theta(x(t))}\big|\leq\big\|\hatXiNjlam-\Xistari{j}\big\|_2\|\Theta(x(t))\|_2\leq\sqrt{k}C_\theta\big\|\hatXiNjlam-\Xistari{j}\big\|_2
\]
for all $t\in[0,T].$ Therefore, applying \eqref{eq:Xi_bound_final} results in
\begin{equation}\label{eq:vec_field_bound}
  \big\|\hatflam(x(\cdot))-f(x(\cdot))\big\|_{\infty}
  \leq\sqrt{k}C_\theta\max_{1\leq j\leq d}\big\|\hatXiNjlam-\Xistari{j}\big\|_2\leq \frac{kC_\theta}{\lambda_{\min}(G)}\big(4\,T\,C_\theta\,\Epsilon + \lambda\big).
\end{equation}
Consequently, if $\lambda=\lambda(N)\to 0$ and $\Epsilon\to 0$ as $N\to\infty$, then $\big\|\hatflam(x(\cdot))-f(x(\cdot))\big\|_{\infty}\to 0$, which completes the proof.\qed

\subsection{Proof generalizations}
\label{subsec:proof_generalizations}
In this section, we discuss possible generalizations of the proof of Theorem~\ref{thm:conv_of_reg_sindy} given in Section~\ref{subsec:proof_of_sindy_convergence}. First, we show it can be generalized to non-equidistant partitions.

\subsubsection{Non-equidistant observation times}
\label{subsubsec:non_equidistant}
  Assume we observe the discrete samples of $x(t)$ at non-equidistant times $0=t_0<t_1<\cdots<t_N=T$ with vanishing mesh. Therefore, let $\Delta t_m:=t_{m+1}-t_m$ for $m=0,\ldots,N-1$, $\Delta t_N:=t_N-t_{N-1}$, and let the mesh $\max_{0\leq m\leq N}\Delta t_m$ tend to $0$ as $N\to\infty$.
  Define $W:=\operatorname{diag}(\Delta t_0,\ldots,\Delta t_N)$. If we replace $G_N$ in \eqref{eq:empirical_Gram} by $\Theta(X)^\top W\,\Theta(X)$, the derivative approximation error \eqref{eq:der_approx_error} by $\big(\frac{1}{\sum_{m=0}^N\Delta t_m}\sum_{m=0}^N\Delta t_m|E_{mj}|^p\big)^{1/p}$ for $1\leq p<\infty$, the objective \eqref{eq:regsindy_problem} by 
  \[
  \big\|W^{1/2}\big(\hatXderj-\Theta(X)\E{j}\big)\big\|_2^2+\lambda\|\E{j}\|_1,
  \]
  and \eqref{eq:R_N} by $\Theta(X)^\top W E$, the proof in Section~\ref{subsec:proof_of_sindy_convergence}
carries over with $h\inner{u}{v}$ replaced by $\inner{u}{Wv}$. The Riemann sums
still converge since the mesh tends to $0$, and by applying Hölder's inequality, Equation~\eqref{eq:Hoelder} becomes
  \[
  \sum_{m=0}^N\Delta t_m|E_{mj}|\leq (T+\Delta t_N)\Epsilonj \quad\text{for every } p\in[1,\infty].
  \] 
 Since $T+\Delta t_N\leq 2T$, bound \eqref{eq:RN_bound} still holds and thus \eqref{eq:lasso_fd_bound} follows as derived in Section~\ref{subsec:proof_of_sindy_convergence}.
  For $t_m=mh$, all weights equal $h$ and all definitions coincide with the original ones.

Next, we show the condition $\Epsilon\to 0$ could be weakened, and that exact recovery can be obtained in an unregularized setup.

\subsubsection{Weaker condition and exact recovery}
\label{subsubsec:no_exact_recovery}
  For $j\in\{1,\ldots,d\}$, the condition $\Epsilonj\xrightarrow[]{N\to\infty}0$ can be replaced by the weaker condition
  \begin{equation}
      \label{eq:RN_convergence}
       \|\RNj\|_2\xrightarrow[]{N\to\infty}0,
  \end{equation}
  where $R_N$ is defined as in \eqref{eq:R_N}. This follows immediately from the proof in Section~\ref{subsec:proof_of_sindy_convergence}: Without \eqref{eq:RN_bound}, \eqref{eq:Xi_bound_final} reads \begin{align}
  \big\|\hatXiNjlam-\Xistari{j}\big\|_2 &= \big\|G_N^{-1}\big(\RNj - \tfrac{\lambda}{2}z\big)\big\|_2\notag \\
  &\leq \big\|G_N^{-1}\big\|_2\,\big(\big\|\RNj\big\|_2 + \tfrac{\lambda}{2}\big\|z\big\|_2\big)\notag \\
  &\leq \frac{2}{\lambda_{\min}(G)}\bigg(\big\|\RNj\big\|_2 + \frac{\lambda}{2}\sqrt{k}\bigg).\label{eq:Xi_bound_final_update}
\end{align}
  Hence, using \eqref{eq:RN_convergence} and letting $\lambda=\lambda(N)\to 0$ for $N\to\infty$, we can still conclude from \eqref{eq:Xi_bound_final_update} that
\[
  \big\|\hatXiNjlam-\Xistari{j}\big\|_2\longrightarrow 0 \quad \text{as} \ \ N\to\infty.
\] 
  It is thus sufficient for convergence of $\hatflam$ to $f$ along the trajectory that $\|\RNj\|_2\xrightarrow[]{N\to\infty}0$ for all $j$, in particular if every column of $E$ is orthogonal to the column space of $\Theta(X)$. Moreover, for every $N\geq N_0$, the unregularized (least-squares) estimator satisfies
  \[
    \hatXiNj=\Xistari{j}
    \ \Longleftrightarrow \
    \RNj=0.
  \]
  In particular, if the derivatives were observed exactly, one would obtain $\hatXiNj=\Xistari{j}$ for every $N\geq N_0$.

Without Assumption~\ref{assump:exactrep}, $f$ cannot be represented by a linear combination of library functions. As we show next, the proof of Theorem~\ref{thm:conv_of_reg_sindy} can be generalized without assuming $f$ lies in the span of the library functions. The limit of the estimated vector field along the trajectory changes from $f$ to its orthogonal projection onto the span of the library functions.

\subsubsection{Convergence without exact representation}
\label{subsubsec:library_projection}
Let Assumptions~\ref{assump:cont}--\ref{assump:gram} hold. In Section~\ref{subsec:proof_of_sindy_convergence}, Assumption~\ref{assump:exactrep} is used in \eqref{eq:ass4_matrix_representation} to derive the first-order optimality condition, and in the last step leading to \eqref{eq:vec_field_bound}. For the first-order condition, define
\[
  H_N:=h\Theta(X)^\top\XderI\in\R^{k\times d}.
\]
Fix $j\in\{1,\ldots,d\}$. Since $\hatXderj=\XderIj+\Ej$ (which we cannot rewrite using \eqref{eq:ass4_matrix_representation} anymore), \eqref{eq:first_order_conditions_proof} becomes
\[
  2G_N\hatXiNjlam-2(H_N)_{\cdot j}-2\RNj+\lambda z=0.
\]
Analogously to the convergence of $G_N$ to $G$ in Section~\ref{subsec:proof_of_sindy_convergence}, by Assumption~\ref{assump:cont} and \ref{assump:lib fn}, $H_N$ converges to $H\in\R^{k\times d}$ given by the Riemann integrals
\[
  H_{ij}:=\int_0^T\theta_i(x(t))\,\xderIj(t)\ddt.
\]
Let $\Xi^\sharp:=G^{-1}H\in\R^{k\times d}$, which is well defined by Assumption~\ref{assump:gram}. Then, \eqref{eq:regsindy_identity} reads
\[
  \hatXiNjlam-\Xi^\sharp_{\cdot j}=G_N^{-1}\big((H_N)_{\cdot j}-(G_N\Xi^\sharp)_{\cdot j}+\RNj-\tfrac{\lambda}{2}z\big).
\]
In particular, exact recovery for $\lambda=0$ and $E=\mathbf{0}$ as in Section~\ref{subsubsec:no_exact_recovery} does not hold, as the right-hand side need not vanish anymore. Since \eqref{eq:GN_bound_inverse}, \eqref{eq:zj_bound} and \eqref{eq:RN_bound} still hold without changes, \eqref{eq:Xi_bound_final} reads
\begin{equation}
\label{eq:updated_411}
\big\|\hatXiNjlam-\Xi^\sharp_{\cdot j}\big\|_2
  \leq\frac{\sqrt{k}}{\lambda_{\min}(G)}\big(4\,T\,C_\theta\,\Epsilonj+\lambda\big)+\frac{2}{\lambda_{\min}(G)}\big\|(H_N)_{\cdot j}-(G_N\Xi^\sharp)_{\cdot j}\big\|_2
  \quad\text{for}\ N\geq N_0,\ \lambda\geq0.
\end{equation}

Since $H_N\to H$, and using \eqref{eq:gram_convergence}, the second term in \eqref{eq:updated_411} converges to $H-G\Xi^\sharp=\mathbf{0}$.
Hence, $\hatXiNjlam\to\Xi^\sharp_{\cdot j}$ if $\lambda=\lambda(N)\to0$ and $\Epsilonj\to0$ as $N\to\infty$.

In the last step, the vector field $\fjstar(x(t))=\inner{\Xistari{j}}{\Theta(x(t))}$ is replaced by $f^\sharp_j(x(t))=\inner{\Xi^\sharp_{\cdot j}}{\Theta(x(t))}$, where $f^\sharp\colon K\to\R^d$ is defined componentwise by $f^\sharp_j(z):=\inner{\Xi^\sharp_{\cdot j}}{\Theta(z)}$. Instead of \eqref{eq:vec_field_bound}, the Cauchy--Schwarz inequality now gives
\[
  \big\|\hatflam(x(\cdot))-f^\sharp(x(\cdot))\big\|_{\infty}
  \leq\frac{kC_\theta}{\lambda_{\min}(G)}\big(4\,T\,C_\theta\,\Epsilon+\lambda\big)+\frac{2\sqrt{k}\,C_\theta}{\lambda_{\min}(G)}\max_{1\leq j\leq d}\big\|(H_N)_{\cdot j}-(G_N\Xi^\sharp)_{\cdot j}\big\|_2,
\]
so $\hatflam$ converges to $f^\sharp$ uniformly along the trajectory if $\lambda=\lambda(N)\to0$ and $\Epsilon\to0$. By the reverse triangle inequality,
\[
  \big\|\hatflam(x(\cdot))-f(x(\cdot))\big\|_{\infty}\xrightarrow{N\to\infty}\big\|f^\sharp(x(\cdot))-f(x(\cdot))\big\|_{\infty},
\]
which is positive if and only if Assumption~\ref{assump:exactrep} does not hold (cf.~Example~\ref{ex:cubicterm}).
The limit $f^\sharp$ is the best approximation of $f$ along the trajectory within the span of the library in the least squares sense on $[0,T]$: Since $\fjstar(x(t))=\xderIj(t)$ by Assumption~\ref{assump:cont}, the definition of $\Xi^\sharp$ gives 
\[
\int_0^T\theta_i(x(t))\big(\fjstar(x(t))-f^\sharp_j(x(t))\big)\ddt=H_{ij}-(G\Xi^\sharp)_{ij}=0 \quad \text{for all} \ \ i\in\{1,\ldots,k\}.
\]
Hence, $f^\sharp_j(x(\cdot))$ is the orthogonal projection of $\fjstar(x(\cdot))$ onto the span of $\theta_1(x(\cdot)),\ldots,\theta_k(x(\cdot))$, and $\Xi^\sharp_{\cdot j}$ is the unique minimizer of $\xi\mapsto\int_0^T\big(\fjstar(x(t))-\inner{\xi}{\Theta(x(t))}\big)^2\ddt$ on $\R^k$. If Assumption~\ref{assump:exactrep} holds, then $\Xi^\sharp=\Xistar$ and $f^\sharp=f$ on $K$.

Finally, we show that the proof of Theorem~\ref{thm:conv_of_reg_sindy} and the obtained convergence rates in Proposition~\ref{prop:fd_consistency} remain valid if we use regularized SINDy with column normalization as in \eqref{eq:normalized_SINDy}.

\subsubsection{Column-normalized regularized SINDy}
\label{subsubsec:normalized_convergence}
Let $D_N:=\operatorname{diag}\big(((G_N)_{11})^{1/2},\ldots,((G_N)_{kk})^{1/2}\big)$, then the first-order optimality condition \eqref{eq:first_order_conditions_proof} becomes 
\[
2G_N\big(\tildeXiNjlam-\Xistari{j}\big)-2\RNj+\lambda D_Nz=0,
\]
so that 
\[
\tildeXiNjlam-\Xistari{j}=G_N^{-1}\big(\RNj-\tfrac{\lambda}{2}D_Nz\big).
\]
Since $(G_N)_{ii}=h\sum_{m=0}^N\theta_i(x(t_m))^2\leq h(N+1)C_\theta^2\leq2TC_\theta^2$, bound \eqref{eq:zj_bound} is replaced by 
\[
\|D_Nz\|_2\leq\sqrt{2T}\,C_\theta\sqrt{k}.
\]
The remaining bounds in the proof carry over, so that \eqref{eq:Xi_bound_final} becomes
\[
\big\|\tildeXiNjlam-\Xistari{j}\big\|_2 \leq \frac{\sqrt{k}}{\lambda_{\min}(G)}\big(4\,T\,C_\theta\,\Epsilonj + \sqrt{2T}C_\theta\lambda\big).
\]
Consequently, only $\lambda$ is replaced by $\sqrt{2T}\,C_\theta\,\lambda$ in the bound, thus the convergence statements still hold if $\lambda=\lambda(N)\to 0$ and $\Epsilonj\to 0$ for $N\to\infty$. The proof of Proposition~\ref{prop:fd_consistency}, as given in Section~\ref{subsec:proof_of_fd_consistency}, also applies to the column-normalized version as it only concerns the first term in \eqref{eq:Xi_bound_final}.

\subsection{Proof of Proposition~\ref{prop:fd_consistency}}
\label{subsec:proof_of_fd_consistency}
Let the setting of Theorem~\ref{thm:conv_of_reg_sindy} hold and fix an arbitrary $j \in \{1,\ldots,d\}$.
\begin{enumerate}[label=(\roman*)]
  \item\label{it:fd1} Let $0 \leq m \leq N-1$. Since $x\in C^2$, a second-order Taylor expansion around $t_m$ ensures existence of $\tau \in (t_m, t_{m+1})$ such that
  \[
    x_j(t_{m+1}) = x_j(t_m) + h\,\xderIj(t_m) + \frac{h^2}{2}\,\xderII_j(\tau).
  \]
  Hence, by \eqref{eq:FD1},
  \[
    E_{mj} = \hatXderI_{mj}-\XderI_{mj} = \frac{x_j(t_{m+1}) - x_j(t_m)}{h} - \xderIj(t_m) = \frac{h}{2}\,\xderII_j(\tau).
  \]
  For $m = N$, expanding around $t_N$ gives $\tau \in (t_{N-1}, t_N)$ such that
  \[
    x_j(t_{N-1}) = x_j(t_N) - h\,\xderIj(t_N) + \frac{h^2}{2}\,\xderII_j(\tau),
  \]
  and thus
  \[
    E_{Nj} = \frac{x_j(t_N) - x_j(t_{N-1})}{h} - \xderIj(t_N) = -\frac{h}{2}\,\xderII_j(\tau).
  \]
  Consequently, for all $0 \leq m \leq N$,
  \begin{equation}\label{eq:E_bound_fd1}
    |E_{mj}| \leq \frac{h}{2}\big\|\xderII_j\big\|_{\infty}.
  \end{equation}
  Since the upper bound in \eqref{eq:E_bound_fd1} is independent of $m$, it follows that
  \[
    \Epsilonj=
    \bigg(\frac1{N+1}\sum_{m=0}^{N}|E_{mj}|^p\bigg)^{1/p}\leq
    \bigg(\frac1{N+1}\sum_{m=0}^{N}\bigg(\tfrac{h}{2}\big\|\xderII_j\big\|_{\infty}\bigg)^p\bigg)^{1/p}=
    \frac{h}{2}\big\|\xderII_j\big\|_{\infty}
  \]
  for every $1\leq p<\infty$. For $p=\infty$, we directly obtain $\Epsiloninfj \leq \frac{h}{2}\big\|\xderII_j\big\|_{\infty}$. Hence, for every $1\leq p\leq\infty$,
  \begin{equation}\label{eq:epsiloni_bound_fd1}
    \Epsilonj\leq \frac{h}{2}\big\|\xderII_j\big\|_{\infty}.
  \end{equation}
  Since $j$ was arbitrary, and $\|\xderII_j\|_{\infty}\leq \|\xderII\|_{\infty}$, we also get
  \begin{equation}\label{eq:epsilon_bound_fd1}
    \Epsilon\leq\frac{h}{2}\big\|\xderII\big\|_{\infty}.
  \end{equation}
  For every $N\geq N_0$ and $\lambda\geq 0$, plugging \eqref{eq:epsiloni_bound_fd1} into \eqref{eq:Xi_bound_final} and \eqref{eq:epsilon_bound_fd1} into \eqref{eq:vec_field_bound}, respectively, gives
  \begin{align*}
    \big\|\hatXiNjlam-\Xistari{j}\big\|_2&\leq \frac{\sqrt{k}}{\lambda_{\min}(G)}\Big(\frac{2T^2C_\theta\|\xderII_j\|_{\infty}}{N}+\lambda\Big), \ \text{and}\\
    \big\|\hatflam(x(\cdot))-f(x(\cdot))\big\|_{\infty}&\leq \frac{kC_\theta}{\lambda_{\min}(G)}\Big(\frac{2T^2C_\theta\|\xderII\|_{\infty}}{N}+\lambda\Big),
  \end{align*}
  which proves~\ref{it:fd1}.
  \item\label{it:fd2} Let $N\geq 2$ and let $1 \leq m \leq N-1$. Since $x\in C^3$, a third-order Taylor expansion around $t_m$ ensures existence of $\tau^+ \in (t_m,t_{m+1})$, $\tau^- \in (t_{m-1},t_m)$ such that
  \begin{align*}
    x_j(t_{m+1}) &= x_j(t_m) + h\,\xderIj(t_m) + \frac{h^2}{2}\,\xderII_j(t_m) + \frac{h^3}{6}\,\xderIII_j(\tau^+),\\
    x_j(t_{m-1}) &= x_j(t_m) - h\,\xderIj(t_m) + \frac{h^2}{2}\,\xderII_j(t_m) - \frac{h^3}{6}\,\xderIII_j(\tau^-).
  \end{align*}
  Hence, by \eqref{eq:FD2}, subtracting both equations gives
  \[
    E_{mj}
    = \frac{x_j(t_{m+1}) - x_j(t_{m-1})}{2h} - \xderIj(t_m)
    = \frac{h^2}{12}\big(\xderIII_j(\tau^+) + \xderIII_j(\tau^-)\big),
    \quad \text{and} \ \ |E_{mj}| \leq \frac{h^2}{6}\big\|\xderIII_j\big\|_{\infty}.
  \]
  Let $m = 0$. Since $t_1=t_0+h$ and $t_2=t_0+2h$, expanding $x_j(t_1)$ and $x_j(t_2)$ around $t_0$ ensures there exists $\tau_1 \in (t_0,t_1)$, $\tau_2 \in (t_0,t_2)$ with
  \begin{align*}
    x_j(t_1)
    &= x_j(t_0)
       + h\,\xderIj(t_0)
       + \frac{h^2}{2}\,\xderII_j(t_0)
       + \frac{h^3}{6}\,\xderIII_j(\tau_1),\\
    x_j(t_2)
    &= x_j(t_0)
       + 2h\,\xderIj(t_0)
       + \frac{(2h)^2}{2}\,\xderII_j(t_0)
       + \frac{(2h)^3}{6}\,\xderIII_j(\tau_2).
  \end{align*}
  Substituting these expansions into the numerator of $\hatXderI_{0j}$ gives
  \begin{align*}
    &-3x_j(t_0)+4x_j(t_1)-x_j(t_2)\\
    &\quad=
    (-3+4-1)x_j(t_0)
    +(4h-2h)\xderIj(t_0)+
    \bigg(4\frac{h^2}{2}-\frac{(2h)^2}{2}\bigg)
    \xderII_j(t_0)
    +\frac{4h^3}{6}\xderIII_j(\tau_1)
    -\frac{8h^3}{6}\xderIII_j(\tau_2)\\
    &\quad=
    2h\,\xderIj(t_0)
    +\frac{4h^3}{6}\xderIII_j(\tau_1)
    -\frac{8h^3}{6}\xderIII_j(\tau_2).
  \end{align*}
  Dividing by $2h$ and subtracting $\xderIj(t_0)$ yields
  \[
    E_{0j} = \frac{h^2}{3}\,\xderIII_j(\tau_1) - \frac{2h^2}{3}\,\xderIII_j(\tau_2), \quad \text{and} \ \  |E_{0j}| \leq h^2\big\|\xderIII_j\big\|_{\infty}.
  \]
  The case $m = N$ is symmetric. Since $\tfrac{1}{6} \leq 1$, it holds for all $0 \leq m \leq N$ that
  \begin{equation}\label{eq:E_bound_fd2}
    |E_{mj}| \leq h^2\big\|\xderIII_j\big\|_{\infty}.
  \end{equation}
  Since the upper bound in \eqref{eq:E_bound_fd2} is independent of $m$, it follows as in~\ref{it:fd1} that
  \begin{equation}\label{eq:epsiloni_bound_fd2}
    \Epsilonj\leq h^2\big\|\xderIII_j\big\|_{\infty}
  \end{equation}
  for every $1\leq p\leq\infty$. Since $j$ was arbitrary, and $\|\xderIII_j\|_{\infty}\leq \|\xderIII\|_{\infty}$, we also get
  \begin{equation}\label{eq:epsilon_bound_fd2}
    \Epsilon\leq\frac{h}{2}\big\|\xderIII\big\|_{\infty}.
  \end{equation}
  For every $N\geq \max\{N_0,2\}$ and $\lambda\geq 0$, plugging \eqref{eq:epsiloni_bound_fd2} into \eqref{eq:Xi_bound_final} and \eqref{eq:epsilon_bound_fd2} into \eqref{eq:vec_field_bound}, respectively, gives
  \begin{align*}
    \big\|\hatXiNjlam-\Xistari{j}\big\|_2&\leq \frac{\sqrt{k}}{\lambda_{\min}(G)}\Big(\frac{4T^3C_\theta\|\xderIII_j\|_{\infty}}{N^2}+\lambda\Big), \ \text{and}\\
    \big\|\hatflam(x(\cdot))-f(x(\cdot))\big\|_{\infty}&\leq \frac{kC_\theta}{\lambda_{\min}(G)}\Big(\frac{4T^3C_\theta\|\xderIII\|_{\infty}}{N^2}+\lambda\Big),
  \end{align*}
  which proves \ref{it:fd2}.\qed
\end{enumerate}

\section{Numerical experiments}
\label{sec:numerics}
In this section, we illustrate our convergence results numerically on the Lorenz system \cite{Lorenz1963}, which is also used as a benchmark example in the original SINDy paper \cite{Brunton2016SINDy} as well as in the paper of Zhang and Schaeffer \cite{ZhangSchaeffer}. Wherever possible, we use the same setup as these two works.  We compare regularized SINDy with least squares and with Algorithm~\ref{algo:STLSQ}, and track the approximation errors as the number of observations $N$ grows.

Following the parameters in \cite{ZhangSchaeffer}, let $x(0)=(-5,10,30)$ and $T=10$. The Lorenz system is given by $\xderI(t)=f(x(t))$, where
\[
f(z) = (\sigma(z_2-z_1),z_1(\rho-z_3)-z_2,z_1z_2-\beta z_3),
\]
with $\sigma=10$, $\rho=28$, and $\beta=8/3$.

The chosen library consists of all $56$ monomials in $(z_1,z_2,z_3)$ of total degree at most $5$, given by
\[
\Theta(z)=(1, z_1,z_2,z_3, z_1^2,z_1z_2,z_1z_3,z_2^2,z_2z_3,z_3^2,z_1^3, \ldots, z_3^5).
\]

Consequently, the seven nonzero entries of the true coefficient matrix $\Xistar\in\R^{56\times 3}$ are given by
\[
\Xistar_{21}=-\sigma,\quad \Xistar_{31}=\sigma,\quad \Xistar_{22}=\rho,\quad \Xistar_{32}=-1,\quad \Xistar_{72}=-1,\quad \Xistar_{43}=-\beta,\quad \Xistar_{63}=1.
\]

\begin{figure}[ht!]
\centering
{\normalsize Coefficient and vector-field errors for increasing~$N$\par}
\vspace{0.4em}
\includegraphics[width=\textwidth]{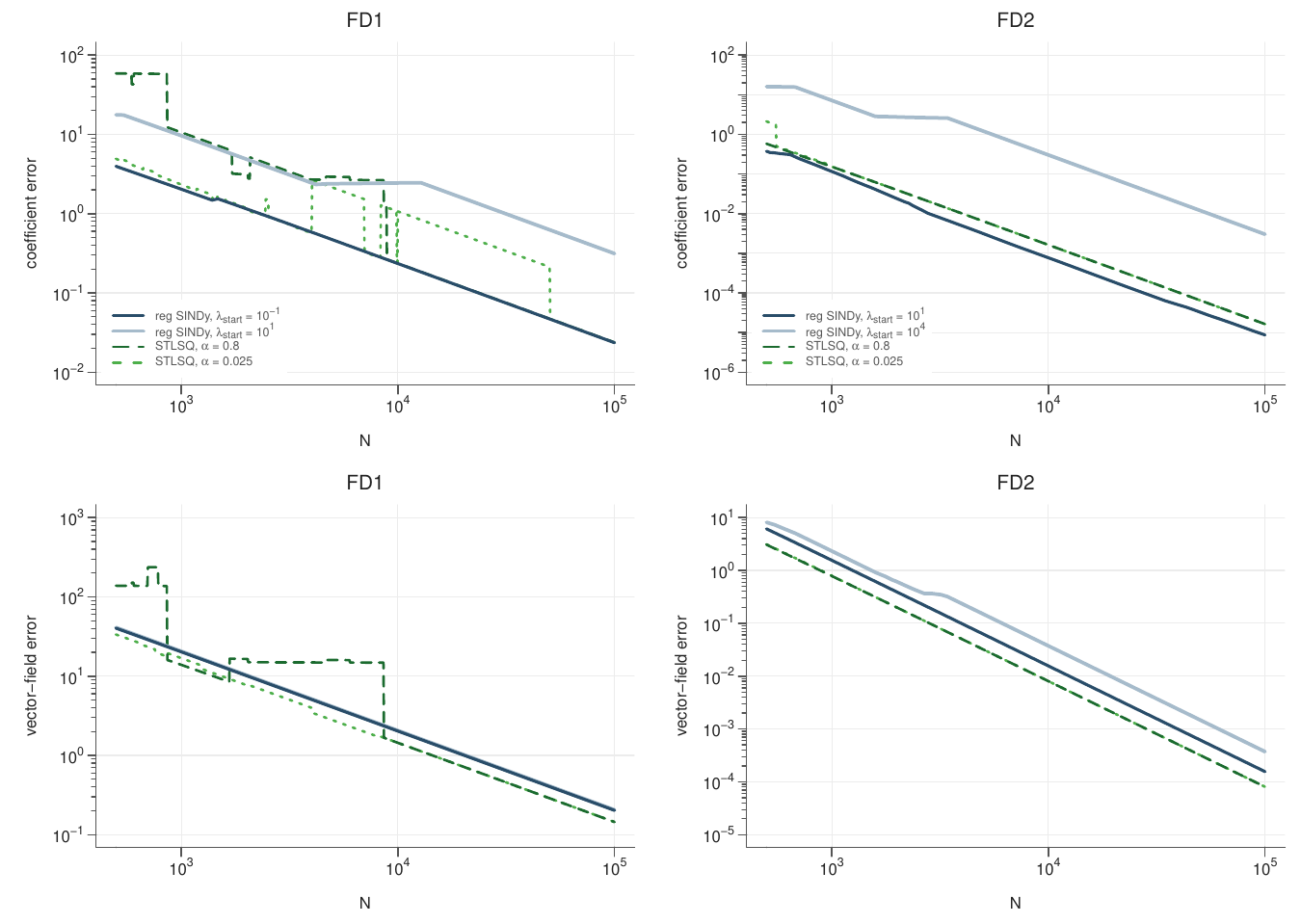}
\caption{Lorenz system: coefficient error $\max_j\|\tildeXiNjlam-\Xistari{j}\|_2$ (top) and vector-field error $\|\tildeflam(x(\cdot))-f(x(\cdot))\|_\infty$ (bottom). Solid lines: regularized SINDy with the column-normalized penalty \eqref{eq:normalized_SINDy} and $\lambda(N)=\lambda_{\mathrm{start}}N^{-r}$, $r=1$ for FD1 (left) and $r=2$ for FD2 (right), computed on $1000$ grids equidistant in $\log N$ with $499\le N\le10^5$, with a small (dark) and a large (light) value of $\lambda_{\mathrm{start}}$. Dashed lines: coefficient and vector-field error computed from the STLSQ (Algorithm~\ref{algo:STLSQ}) output with thresholds $\alpha=0.8$ and $\alpha=0.025$.}
\label{fig:convergence}
\end{figure}

As in Section~\ref{subsec:regularized_SINDy}, we assume to observe a high-frequency sample of the solution $x(t)$ at equidistant times for varying $N$. The approximated derivative matrix $\hatXderI=\XderI+E$ is computed entrywise by the first- and second-order finite differences \eqref{eq:FD1} and \eqref{eq:FD2}, which we will refer to as FD1 and FD2 in Table~\ref{tab:lambda_start_normalized} and Figure~\ref{fig:convergence}.

For each column, the regularized SINDy solution $\hatXiNjlam$ from Definition~\ref{deff:SINDy_setup} and the column-normalized solution $\tildeXiNjlam$ \eqref{eq:normalized_SINDy} are computed. 
Due to Theorem~\ref{thm:conv_of_reg_sindy} and Proposition~\ref{prop:fd_consistency}, we choose $\lambda(N)=\lambda_{\mathrm{start}}N^{-1}$ for \eqref{eq:FD1} and $\lambda(N)=\lambda_{\mathrm{start}}N^{-2}$ for \eqref{eq:FD2} to ensure convergence at the respecitve rates for both schemes. 
The values of $\lambda_{\mathrm{start}}$ range from the least-squares error to the sparsest models whose error is at most ten times the least-squares error.

\begin{table}[ht!]
\centering\footnotesize
{\normalsize Vector field error and sparsity for different values of~$\lambda_{\mathrm{start}}$\par}
\vspace{0.4em}
\setlength{\tabcolsep}{4pt}
\begin{tabular}{llccc}
\toprule
 & & \multicolumn{3}{c}{$\|\tildeflam(x(\cdot))-f(x(\cdot))\|_\infty$ (\% nonzero coefficients)}\\
\cmidrule(lr){3-5}
 & $\lambda_{\mathrm{start}}$ & $N=10^{3}$ & $N=10^{4}$ & $N=10^{5}$\\
\midrule
FD1 & $0$ (least squares) & $20.2$ (100\%) & $2.02$ (100\%) & $0.202$ (100\%)\\
\cmidrule(lr){2-5}
 & $10^{-2}$ & $20.2$ (65\%) & $2.02$ (45\%) & $0.202$ (35\%)\\
 & $10^{0}$ & $20.3$ (34\%) & $2.03$ (31\%) & $0.203$ (29\%)\\
 & $10^{2}$ & $20.8$ (20\%) & $2.07$ (20\%) & $0.458$ (23\%)\\
 & $10^{4}$ & $65.4$ (10\%) & $16.6$ (14\%) & $6.56$ (16\%)\\
\midrule
FD2 & $0$ (least squares) & $1.56$ (100\%) & $1.56\cdot10^{-2}$ (100\%) & $1.55\cdot10^{-4}$ (100\%)\\
\cmidrule(lr){2-5}
 & $10^{0}$ & $1.54$ (76\%) & $1.55\cdot10^{-2}$ (70\%) & $1.56\cdot10^{-4}$ (61\%)\\
 & $10^{1}$ & $1.55$ (63\%) & $1.56\cdot10^{-2}$ (56\%) & $1.56\cdot10^{-4}$ (51\%)\\
 & $10^{2}$ & $1.55$ (50\%) & $1.56\cdot10^{-2}$ (38\%) & $1.56\cdot10^{-4}$ (40\%)\\
 & $10^{3}$ & $1.65$ (28\%) & $1.69\cdot10^{-2}$ (30\%) & $1.69\cdot10^{-4}$ (30\%)\\
 & $10^{4}$ & $2.32$ (22\%) & $3.73\cdot10^{-2}$ (23\%) & $3.72\cdot10^{-4}$ (22\%)\\
 & $10^{5}$ & $5.96$ (14\%) & $4.03\cdot10^{-1}$ (19\%) & $4.40\cdot10^{-3}$ (18\%)\\
\bottomrule
\end{tabular}

\caption{Lorenz system: vector-field error $\|\tildeflam(x(\cdot))-f(x(\cdot))\|_\infty$ and, in parentheses, the percentage of nonzero entries of the estimated coefficient matrix ($168$ entries, of which $7$ are nonzero in $\Xistar$) for regularized SINDy with the column-normalized penalty \eqref{eq:normalized_SINDy}. FD1 and FD2 denote the finite differences \eqref{eq:FD1} and \eqref{eq:FD2}, and $\lambda(N)=\lambda_{\mathrm{start}}N^{-r}$ with $r=1$ for FD1 and $r=2$ for FD2. The values of $\lambda_{\mathrm{start}}$ range from the least-squares regime to the sparsest models whose error at $N=10^3$ is at most ten times the least-squares error.}
\label{tab:lambda_start_normalized}
\end{table}

Without column normalization, the degree-5 monomials take values up to $10^8$. Hence, the corresponding estimated coefficients are so small that their $\ell^1$-penalty is negligible. They are thus not removed for the same values of $\lambda_{\mathrm{start}}$, resulting in at least $70\%$ nonzero coefficients for FD1, and at least $83\%$ for FD2 (cf.~Example~\ref{ex:counterexample}). Since column normalization removes this scale dependence, Table~\ref{tab:lambda_start_normalized} summarizes the resulting vector-field error and the percentage of nonzero coefficients of the column-normalized estimator \eqref{eq:normalized_SINDy} for different values of $\lambda_{\mathrm{start}}$. 

All true terms are kept on the three grids for $\lambda_{\mathrm{start}}\leq 7$ (FD1) and $\lambda_{\mathrm{start}}\leq 600$ (FD2) for all tested values. In particular, for FD2 and $\lambda_{\mathrm{start}}=10^2$, the seven true terms are among only $40\%$ of nonzero coefficients at $N=10^5$, and the vector-field error remains within $1\%$ of least squares. For the largest values of $\lambda_{\mathrm{start}}$, the models become very sparse with only $10$--$19\%$ nonzero coefficients. Even though some true terms are removed, the vector-field error still decreases with increasing data samples. 

Figure~\ref{fig:convergence} displays the convergence of the coefficient and vector-field error for increasing $N$ compared to Algorithm~\ref{algo:STLSQ} for $\alpha=0.8$ (choice of \cite{ZhangSchaeffer}) and $\alpha=0.025$ (choice of \cite{Brunton2016SINDy}). STLSQ reaches the respective orders of the finite-difference schemes once it recovers the true support. This is possible as the absolute value of all true coefficients is larger than both selected thresholds $\alpha$ (cf.~Remark~\ref{rem:relation_to_stlsq} how rescaling could prevent recovery of the true support).
For regularized SINDy, the vector-field error decays at the respective order obtained in Proposition~\ref{prop:fd_consistency} (cf.~Section~\ref{subsubsec:normalized_convergence} for the column-normalized version). The plots for $\lambda_{\mathrm{start}}=10^1$ (FD1) and $\lambda_{\mathrm{start}}=10^4$ (FD2) show that sparser models still lead to convergence of the same order (with a larger constant) even when true terms are removed. 

\bibliographystyle{siam}
\bibliography{ref}

\end{document}